\documentclass[a4paper,12pt]{amsart}
\usepackage{amsmath}
\usepackage{amsthm}
\usepackage{amssymb}
\usepackage[utf8]{inputenc}
\usepackage[T1]{fontenc}
\usepackage{graphicx}
\usepackage{bibentry}
\usepackage{enumitem}
\usepackage{pgfplots}
\pgfplotsset{compat=1.18}
\usepackage{tikz}

\usepackage{hyperref}

\numberwithin{equation}{section}
\numberwithin{equation}{subsection}

\theoremstyle{plain}

\newtheorem{lemma}[equation]{Lemma}
\newtheorem{proposition}[equation]{Proposition}

\newtheorem{thm}[equation]{Theorem}
\newtheorem{cor}[equation]{Corollary}

\newtheorem{properties}[equation]{Properties}

\theoremstyle{definition}
\newtheorem{example}[equation]{Example}
\newtheorem{remark}[equation]{Remark}

\newtheorem{definition}[equation]{Definition}

\newtheorem{ex}[equation]{Example}

\newtheorem{bekezdes}[equation]{}

\newcommand{\al}{\alpha}

\newcommand{\sig}{\sigma}
\newcommand{\sigdu}{\sigma^\vee}
\newcommand{\w}{\omega}
\newcommand{\Q}{\mathbb{Q}}
\newcommand{\C}{\mathbb{C}}
\newcommand{\Z}{\mathbb{Z}}

\newcommand{\Se}{\mathcal{S}}

\newcommand{\cQ}{\mathcal{Q}}

\newcommand{\R}{\mathbb{R}}
\newcommand{\V}{\mathcal V}
\newcommand{\Na}{\mathbb{N}}
\newcommand{\cl}[1]{\left\lceil{#1}\right\rceil}
\newcommand{\fl}[1]{\left\lfloor{#1}\right\rfloor}
\newcommand{\cp}[4]{S\left((#1,#2),(#3,#4)\right)}
\newcommand{\oo}{\mathfrak{o}}
\def\ZZ{\mathbb{Z}}

\DeclareMathOperator{\lcm}{lcm}
\DeclareMathOperator{\Hom}{Hom}

\usepackage[margin=2.3cm]{geometry}

\title[Cyclic quotient singularities and numerical semigroups]{Cyclic quotient surface singularities and proportionally modular numerical semigroups}

\author[Zs. Baja]{Zsolt Baja}
\address{Babe\c{s}-Bolyai University, Faculty of Mathematics and Computer Science,\newline \hspace*{6mm} 
Str. Mihail Kog\u{a}lniceanu nr. 1, 400084 Cluj-Napoca, Romania}
\email{zsolt.baja@ubbcluj.ro}

\author[T. L\'aszl\'o]{Tam\'as L\'aszl\'o}
\address{Babe\c{s}-Bolyai University, Faculty of Mathematics and Computer Science,\newline \hspace*{6mm} 
Str. Mihail Kog\u{a}lniceanu nr. 1, 400084 Cluj-Napoca, Romania}
\email{tamas.laszlo@ubbcluj.ro}

\author[A. N\'emethi]{Andr\'as N\'emethi}
\address{HUN-REN Alfr\'ed R\'enyi Inst. of Math.,  
Re\'altanoda u. 13-15, H-1053, Budapest, Hungary \newline \hspace*{3mm}
ELTE, 
P\'azm\'any P\'eter s\'et\'any 1/A, 1117, Budapest, Hungary \newline \hspace*{3mm}
Babe\c{s}-Bolyai Univ., 
str. M. Kog\u{a}lniceanu 1, 400084 Cluj-Napoca, Romania \newline \hspace*{3mm}
BCAM, 
Mazarredo, 14 E48009 Bilbao, Basque Country, Spain}
\email{nemethi.andras@renyi.hu}

\thanks{Zs.B.  acknowledges  the support of the project `Singularities and Applications' - CF 132/31.07.2023 funded by the European Union - NextGenerationEU - through Romania's National Recovery and Resilience Plan. T.L. was supported by the `J\'anos Bolyai Research Scholarship' of the Hungarian Academy of Sciences. A.N. is partially supported by NKFIH Grant `\'Elvonal (Frontier)' KKP 144148.}

\begin{document}

\begin{abstract}
This paper establishes a geometric framework connecting proportionally modular numerical semigroups to cyclic quotient surface singularities. By examining Seifert structures and toric geometry, we prove that proportionally modular semigroups coincide with semigroups represented by good $\mathbb{C}^*$ actions of cyclic quotient singularities, unifying in this way their Diophantine and quotient characterizations. Using this geometric setting, explicit closed formulas for key algebraic invariants—such as the genus and Frobenius number—are derived, and an open question of Rosales and Garc\'ia-S\'anchez regarding the characterization of modular numerical semigroups is fully answered.    
\end{abstract}

\maketitle

\section{Introduction}

\subsection{} The theory of numerical semigroups -- submonoids of $\Z_{\geq 0}$ with finite complement -- has a long history with many interactions with commutative algebra, algebraic geometry and number theory, cf. \cite{Assibook}. As a particular example, an interesting and rich bridge between numerical semigroups and   singularity theory was established recently through the notion of \emph{representable semigroups}, see \cite{art_sf,art_lb,art_lbn}.

A numerical semigroup $\Se$ is called representable if it can be realized via the geometry/topology of a normal weighted homogeneous surface singularity $(X,o)$ with rational homology sphere link. 
Indeed,  the coordinate ring $R$ of a weighted homogeneous singularity $(X,o)$ is $\mathbb{Z}_{\geq 0}$-graded, $R=\oplus _{\ell\geq 0} R_\ell$, and it defines naturally a numerical semigroup 
by $\Se=\{\ell\,:\, R_\ell\not=0\}$.
If the link of the singularity is a rational homological sphere (as is the case treated in the present note), then $\mathcal{S}$  is encoded by a Seifert structure of the link,
characterized by its normalized Seifert invariants $(-b_0; (\alpha_i, \omega_i)_{i=1}^d)$. This, so-called \emph{Seifert structure}, determines the corresponding canonical equivariant resolution graph $\Gamma$ as well.  In this way, the semigroup $\Se$ can also be defined combinatorially by:
\[
\mathcal S_{\Gamma}
 =\Big\{\ell\in\mathbb Z_{\geq 0}: 
 b_0\ell-\sum_{i=1}^d\Big\lceil\frac{\omega_i\ell}{\alpha_i}\Big\rceil\geq 0\Big\}.
\]

A numerical semigroup $\Se$ is called representable if it equals with $\Se_\Gamma$
for some equivariant resolution graph $\Gamma$ (or Seifert structure of the link). 
The study of representable semigroups is fundamentally important because it provides a new explicit translation scheme between geometric/to\-po\-lo\-gi\-cal invariants of surface singularities and algebraic/arithmetic invariants of semigroups. For example, geometric invariants like the delta invariant of the central curve and the geometric genus of the ambient singularity $(X,o)$ 
(both computed via singularity theory) combined leads to a genus formula for the semigroup $\Se$ (\cite{art_lbn}). Or,  special cycles associated with the resolution of 
$(X,o)$ provide explicit formula for the Frobenius number (\cite{art_sf}).  Moreover, the combinatorial structure of the canonical equivariant resolution graph (or, equivalently, the Seifert structure) offers a geometric framework to resolve non-trivial Diophantine problems in numerical semigroup theory, as confirmed by the present article as well. 
\vspace{0.2cm}

In this paper, using toric geometry and by analyzing cyclic quotient surface singularities, we show that their associated representable semigroups coincide with the class of \emph{proportionally modular numerical semigroups}.

These semigroups were introduced and  studied (combinatorially)
by Rosales et.al \cite{PMdef03}. Defined as the set of non-negative integer solutions to a Diophantine inequality 
\[
S(a,b,c)=\{x\in\mathbb Z_{\geq0}: ax\bmod b\leq cx\},
\]
this class has attracted significant attention due to its structural elegance and computational applications, see eg. \cite{EquivPMineq, Modularedim3, PMdef03, Msgp05, art_pmquotient, PMgen08, book_nsgp, OjedaRos} and the references therein.
There are several results regarding equivalent characterizations of these semigroups: in \cite{PMgen08} it was shown that proportionally modular numerical semigroups are precisely those semigroups posessing an ordered minimal set of generators $g_1,\dots,g_e$ satisfying $\gcd(g_i,g_{i+1})=1$ and $g_{i-1}+g_{i+1}\equiv 0 \mod{g_i}$, or, the work of \cite{art_pmquotient, EquivPMineq} demonstrated that these semigroups can be characterized as quotients of numerical semigroups generated by two relatively prime integers. Computing key invariants -- such as the Frobenius number and the genus --, for proportionally modular semigroups has been a major research focus. Eg., \cite{OjedaRos} provided certain classical formulas by describing the  Ap\'ery set via the quotient characterization, while  \cite{Cabanillas} developed an arithmetic approach involving continued fractions, producing detailed (and relatively complex) formulas for several invariants and proving the Wilf conjecture for this class of semigroups. 

In particular, when $c=1$, the semigroup $S(a,b,1)$ is called a \emph{modular numerical semigroup}. While Robles-P\'erez and Rosales \cite{Modularedim3} characterized modular numerical semigroups with embedding dimension 3, a fundamental open problem posed in the monograph of Rosales and Garc\'ia-S\'anchez \cite{book_nsgp} remained unanswered: 
\begin{center}
\emph{What additional structural conditions must be imposed on the minimal generators of a proportionally modular numerical semigroup to characterize modularity?}
\end{center}

\subsection{}
The aim of the present article is to give a geometric interpretation of these semigroups by explaining why the defining inequalities are naturally related to cyclic quotient singularities and toric geometry of 2-dimensional cones,  or how a chosen generating system of the semigroup determines a Seifert structure. This interpretation, on the one hand, unifies the existing arithmetic descriptions and, on the other hand, allows us to provide the characterization of modularity.  
\vspace{0.2cm}

The main results of this paper are summarized as follows.

\bekezdes {\bf (Equivalence) Characterization Theorem.}
In Theorem~\ref{thm:equivalence} we prove that a numerical semigroup is proportionally modular if and only if it is the projection to one coordinate of the lattice points in a rational two-dimensional cone; equivalently, it is a quotient of a numerical semigroup of embedding dimension two, or it is represented by a Seifert structure on a cyclic quotient surface singularity. Thus, `cone projection' is the common mechanism behind the Diophantine, quotient, and singularity-theoretic descriptions. We also give explicit transformations between a \emph{Diophantine representation} $S(a,b,c)$ and the Seifert data $(-1;(\alpha_1,\omega_1),(\alpha_2,\omega_2))$ of a canonical equivariant resolution of a cyclic quotient singularity, see section \ref{ss:DiophrepSeifert}.

\bekezdes {\bf Toric and Minimal Representations.}
Using the toric geometry of cyclic quotient singularities $X_{n,q}$ we give an explicit dictionary between the generators of the proportionally modular semigroup and the Seifert invariants $(-1; (\alpha_1, \omega_1), (\alpha_2, \omega_2))$ of the  canonical equivariant resolution graph $\Gamma$. 

In more detail, we consider the Hilbert basis $Q_0,\ldots,Q_{r+1}$ of the semigroup $\sigma^\vee\cap\mathbb Z^2$ associated with the cyclic quotient singularity $X_{n,q}$, and let the central exceptional component correspond to a primitive vector $P\in\sigma\cap\mathbb Z^2$. Then
\[
g_i=P\cdot Q_i,\qquad 0\leq i\leq r+1,
\]
generate $\mathcal S_{\Gamma}$. The recurrence relations among the $Q_i$ yield
$g_{i-1}+g_{i+1}=a_i g_i$ 
where the \emph{sequence of buds} $\{a_1,\dots,a_r\}$ is given by the continued fraction expansion of $n/(n-q)=[[a_1,\ldots,a_r]]$.
The ordered set of these \emph{toric generators} form a so-called \emph{bamboo sequence} and its \emph{bud fraction} $n/(n-q)$ records the characteristics of the ambient singularity $X_{n,q}$. Conversely, every (not necesarilly minimal) bamboo sequence generating a proportionally modular semigroup determines a unique \emph{toric representation}: its bud fraction determines $(n,q)$, while its first two terms determine the distinguished vector $P$, see Lemma \ref{lm:prop_trep}.

Furthermore, in Theorem \ref{thm:min_repr} we characterize minimal representations and provide an algorithmic procedure to reduce any non-minimal representation to a minimal one.

\bekezdes {\bf Formulas for the genus and the Frobenius number.}
Using the general formulas from \cite{art_sf} and \cite{art_lbn}, we derive concise, but simple, closed formulas for the genus (Theorem \ref{thm:genus}) and Frobenius number (Theorem \ref{thm:Frob}) of proportionally modular numerical semigroups in terms of toric representations. These formulas, due to the presence of the continued fraction, are more oriented towards to the Cabanillas formulas \cite{Cabanillas}, although our approach, eg. in the case of the Frobenius number, clearly explains its complexity using the involved special cycles associated with the resolution. 

\bekezdes {\bf Solution to Rosales and García-Sánchez’s Open Question.}
We fully answer this question by providing a complete characterization of modular numerical semigroups in terms of their minimal toric generators $g_1, \dots, g_e$ and the denominator $n$ of their bud fraction: $\Se$ is modular if and only if $\gcd(g_1, g_e) = n$, or $g_1 \equiv 1 \pmod n$, or $g_e \equiv 1 \pmod n$, see Theorem \ref{thm_minimality}. Furthermore, the provided geometric characterization of the modularity recovers also the classical genus formula for these semigroups.

\subsection{The structure of the paper}
In Section \ref{s:prelim}  we review essential background from the topology and geometry of normal surface singularities, including the combinatorics of the resolution, special cycles, and in particular cyclic quotient singularities. We also recall the definitions and basic arithmetic properties of proportionally modular numerical semigroups and introduce the notion of bamboo sequences and their bud fractions.

Section \ref{s:SeifertCQS} starts with the review of the necessary notions regarding weighted homogeneous surface singularities and representable semigroups, then explores the (non-unique) Seifert structures on cyclic quotient singularities, establishing arithmetic relations on their associated canonical equivariant resolution graphs.

In Section \ref{s:SgpCQS}  we state and prove the characterization theorem, connecting proportionally modular numerical semigroups, cone projection semigroups, quotients of semigroups with two generators, and cyclic quotient singularities. We further develop the toric  perspective to define toric representations and generators and characterize minimal representations.

In Section \ref{s:Formulas}, using the general formulas and specific geometric properties of the resolutions of cyclic quotient singularities, we derive explicit formulas for the genus and the Frobenius number, illustrating the computations with a detailed example.

Section \ref{s:modular} specializes our toric framework to the modular case, leading to a complete characterization that solves \cite[Open Problem 5.46]{book_nsgp}. Finally, we offer a geometric proof of the classical genus formula for modular numerical semigroups.

\section{Preliminaries}\label{s:prelim}

\subsection{Some ingredients from the theory of normal surface singularities}\

\bekezdes {\bf Resolutions and the lattice of cycles.}
\label{sec:lattice} \
We consider a complex analytic normal surface singularity $(X,o)$ whose link $\Sigma$ is a rational homology sphere. We fix a good resolution  $\pi:\tilde X\to X$ with dual resolution graph $\Gamma$ whose set of vertices is denoted by $\V$. Let $\{E_v\}_{v\in \V}$ be the irreducible components of the exceptional set $\pi^{-1}(o)$. Note that the link $\Sigma$ is a 
rational homology sphere if and only if $\Gamma$ is a tree and all $E_v$ are rational. 

The lattice of integral cycles is defined as  $L:=H_2(\tilde X,\mathbb{Z})$. It  is generated by the (classes of) exceptional divisors $\{E_v\}_{v\in \V}$ and is endowed with the non-degenerate negative definite intersection form $I=(E_v,E_w)_{v,w}$. By convention,
the determinant $\det(\Gamma)$ of the graph  is $\det(-I)$ (which is always positive).

The dual lattice  $L':= \Hom_{\ZZ}(L,\ZZ)$ can be identified with $H^2(\tilde{X},\ZZ)\simeq H_2(\tilde{X}, \Sigma, \ZZ)$, and the intersection form gives an embedding $L\subset L'$ with factor  
$H:=L'/L\cong H_1(\Sigma,\ZZ)$.  

The lattice $L'$ embeds into the space of rational cycles $L_{{\mathbb Q}}:=
 L\otimes {\mathbb Q}$ and it can also  be identified  with $\{l'\in L_{{\mathbb Q}}\,:\, (l',L)\in \ZZ\}$, where here $(\cdot,\cdot)$  is the extension of the intersection form to $L_{{\mathbb Q}}$. In this terminology, the module $L'$ over $\ZZ$ is  generated by the rational cycles  $E^*_v\in L_{{\mathbb Q}}$,
$v\in \V$,  where we prefer the convention $(E_v^*,E_u)=-1$ for $u= v$ and $0$ otherwise. 

The inclusion $L\subset L'$  in the bases $\{E_v\}_v$ and $\{E_v^*\}_v$  is given by the matrix 
$-I$, i.e.,  $E_v=-\sum_{u\in \V} (E_v,E_u) E_u^*$. Conversely, considering $\{E_v\}_v$ and $\{E_v^*\}_v$ as different bases of the vector space $L_{\mathbb{Q}}$, the $E_v$-coefficient of $E^*_{u}$ equals the positive rational number $(E^*_{u},-E^*_v)=(-I^{-1})_{uv}$. This, multiplied by $\det(\Gamma)$ is the determinant of the subgraph obtained from $\Gamma$ by removing the shortest path connecting $u$ and $v$ and the adjacent edges.  

For more details on lattices associated with normal surface singularities and resolution graphs we refer to \cite{book_nemethi}.

\bekezdes{\bf Special cycles.}\label{ss:speccycles} \
First, we consider the {\it (anti-)canonical cycle} $Z_K$ associated with $\Gamma$ as the rational cycle determined  by the
linear system of {\it adjunction relations} $(Z_K,E_v)=(E_v,E_v)+2$ for all $v\in \V$.  In particular, $Z_K\in L'$,  it can also be written as
\begin{equation}\label{ZK-E}
Z_K-E=\sum_{v\in \V} (\delta_v-2) E^*_v,
\end{equation}
where $E=\sum_{v\in \V}E_v$ and $\delta_v$ is the valency of $v$ in $\Gamma$. Note that $Z_K$, as a rational divisor supported at the exceptional locus, is numerically equivalent to the negative of the canonical divisor of  the smooth complex analytic surface $\tilde X$.

$L_{\mathbb{Q}}$ has  a natural partial ordering with respect to the $\{E_v\}_v$ basis: 
for $l'_1,l'_2\in L_{\mathbb{Q}}$ with $l'_i=\sum_v l'_{iv}E_v$ ($i=\{1,2\}$) one 
writes $l'_1\geq l'_2$  whenever  $l'_{1v}\geq l'_{2v}$ for all $v\in\V$. 
We say that $l'$ is an effective rational cycle if $l'\geq 0$. 
We write $l'>0$ whenever $l'\geq 0$ and $l'\not=0$. 

\vspace{0.2cm}

We define the Riemann-Roch function $\chi:L'\to \mathbb{Z}$ as
$\chi(l')=(Z_K-l',l')/2$ for any $l'\in L'$. It satisfies the symmetry $\chi(Z_K-l')=\chi(l')$. We have the following geometrical interpretation: for any integral effective cycle $l\in L_{>0}$ the Riemann-Roch theorem gives $\chi(l)=h^0(\mathcal{O}_l)-h^1(\mathcal{O}_l)$.
\vspace{0.2cm}

Given a cycle $l'\in L'$ we denote by $[l']\in H$ its class in $H=L'/L$.
Then $L'$ admits a partition parametrized by the group $H$,  where for any $h\in H$ one sets 
$L'_h=\{l'\in L'\mid [l']=h\}\subset L'$. In particular, $L'_0=L$.
Given any $h\in H$ one can define the unique minimal representative $r_h$ of $h$ in 
$L'_h\cap L'_{\geq 0}$ such that if $r_h:=\sum_v l'_v E_v$ then $[r_h]=h$  and 
$0\leq l'_v<1$ for every $v$.

The set $\Se'_\Q:=\{l'\in L_\Q \ | \ (l',E_v)\leq 0 \ \mbox{for all} \ v\in \V\}$ 
is a cone generated over $\Q_{\geq 0}$ by $\{E^*_v\}_v$. Then $\Se':=\Se_\Q\cap L'$ is a monoid of anti-nef rational cycles of $L'$ which is generated over $\mathbb{Z}_{\geq 0}$ by the cycles $E^*_v$. $\Se'$ is called the \emph{Lipman cone}. 

Let us write $l'\in \Se'$ as $l'=\sum_v l^*_v E^*_v$ with $l^*_v\geq 0$. Then the set of vertices where $l^*_v>0$ is the called the set of {\it arrows} of $l'$ with multiplicities  $l^*_v$.   

Note that the Lipman cone also admits a natural equivariant partition $\Se'_{h}=\Se'\cap L'_h$ indexed  by $H$. In particular, $\Se'_0\subset L$ is a monoid.  By Artin \cite{Artin}, $\Se'_0\setminus \{0\}$ admits a unique minimal element,  $Z_{min}$, called the 
 minimal cycle (or Artin's fundamental cycle). 

More generally, for any $h$ there exists a unique  \emph{minimal cycle} $s_h:=\min \{\Se'_{h}\}$, see eg. \cite{NemOSZ}. Note that $s_0=0$.

In the sequel we recall the  \emph{generalized Laufer's algorithm} (\cite[Lemma 7.4]{NemOSZ}) that can be used to calculate $s_h$. 

More generally, for any $l'\in L'$ there exists a unique
minimal element $s(l')\in \Se'$  such that $l'\leq s(l')$ and $[s(l')]=[l']\in H$. It  can be obtained by the following algorithm. Set $x_0:=l'$. Then one constructs  a computation sequence $\{x_i\}_i$ as follows. If $x_i$ is already constructed and $x_i\not\in\Se'$ then there exists some $E_{u_i}$ such that $(x_i,E_{u_i})>0$. Then take $x_{i+1}:=x_i+E_{u_i}$ (for some choice of $E_{u_i}$) and test $x_{i+1}$ instead of $x_i$. The procedure
stops after finitely many steps (ie. when $x_t\in \Se'$) and then necessarily $x_t=s(l')$.

The point is  that $r_h\leq s_h$ and $s(r_h)=s_h$, hence the above algorithm produces $s_h$ from
$r_h$. In general $r_h\neq s_h$. (This fact does not contradict the minimality of $s_h$ in $\Se'_h$ since $r_h$ might not sit in $\Se'_h$.) 

Furthermore, if we start with $l'=E$ then the algorithm produces $Z_{min}$. This is the original algorithm defined by Laufer in \cite{Laufer-rational}.

\vspace{2mm}

The analytic counterpart of $\mathcal{S}'_0$ is the following semigroup. 
 Any analytic function $f:(X,o)\to (\mathbb{C},0)$ determines an effective principal divisor $(\pi\circ f)=(f)_{\Gamma}+St(f)$, where $(f)_{\Gamma}$ is a cycle in $L_{>0}$ and $St(f)$ is supported by the strict transform of $\{f=0\}$. We collect the set of such  cycles in
\begin{equation}\label{eq:san}
\mathcal{S}_{an}:=\{(f)_{\Gamma} \, : \, f\in \mathfrak{m}_{(X,o)}\}\cup\{0\}.\end{equation}
Then, in fact, $((f)_{\Gamma}, E_v)\leq 0$ for any $v\in \mathcal{V}$, hence $\mathcal{S}_{an}$ is a subsemigroup of the (integral) Lipman cone $\mathcal{S}'_{0}$.

\begin{ex}\label{ss:ratsing} {\bf (Rational singularities)} 
Recall that a normal surface singularity $(X,o)$ is rational if its geometric genus vanishes (ie. $p_g:=H^1(\tilde X,\mathcal{O}_{\tilde X})=0$). For a fixed good resolution, this can be characterized topologically by the identity $\chi(Z_{min})=1$, cf. \cite{Artin}.

 If $(X, o)$ is rational (and $\pi$ is an  arbitrary resolution) then  $\mathcal{S}_{an}=\mathcal{S}'_{0}$.
\end{ex}

\bekezdes {\bf Some  properties of $s_{h}$.}\label{ss:bup_sh}

In this subsection we recall important general properties of the minimal cycles $s_h$,  $h\in H$. 

We consider two good resolutions of a normal surface singularity $(X,o)$ with dual graphs $\Gamma$ and $\Gamma_{b}$  such that $\Gamma_{b}$ is obtained from $\Gamma$ by blowing-up a point of the exceptional divisor. The newly created irreducible component will be denoted  by $E_{new}$. Furthermore, we will use the notation $L_{\Gamma}, L_{\Gamma_b}$, resp. $L'_{\Gamma}, L'_{\Gamma_b}$ for the corresponding lattices. Also, $(\ , )_{\Gamma}$ and $(\ ,)_{\Gamma_b}$ will denote the intersection forms in $L_{\Gamma}\otimes \mathbb{Q}$ and in  $L_{\Gamma_b}\otimes \mathbb{Q}$  respectively.  

Then the blow-up induces the following maps: the homological projection $\psi_*:L_{\Gamma_b}\to L_{\Gamma}$ (and its extension to $L_{\Gamma_b}\otimes\mathbb{Q}$, denoted by the same $\psi_*$) is given by $\psi_*(\sum_{v\in \mathcal{V}(\Gamma)}l_vE_{v,\Gamma_b}+l_{new}E_{new})=\sum_{v\in \mathcal{V}(\Gamma)}l_vE_{v,\Gamma}$, and the cohomological pullback $\psi^*:L'_{\Gamma}\to L'_{\Gamma_b}$ defined by $\psi^*(\sum_{v\in \mathcal{V}(\Gamma)}l_vE_{v,\Gamma})=\sum_{v\in \mathcal{V}(\Gamma)}l_vE_{v,\Gamma_b}+\bar l E_{new}$, where $\bar l=l_v$ if we \emph{blow-up the vertex $v$} (ie. a smooth point of the exceptional divisor on $E_v$), or $\bar l=l_v+l_{w}$ if we \emph{blow-up an edge}, ie. the intersection point of $E_v$ and $E_w$.  

Then, the following identities hold, see eg. \cite{NFiltlattice}.
\begin{properties}\label{prop:homproj} 
 (1)   \  $\psi_*\psi^*(l')=l'$  and the projection formula $(\psi^*(l'),l)_{\Gamma_b}=(l',\psi_*(l))_{\Gamma}$;\\
 (2) \ $(\psi^*(l'),\psi^*(l''))_{\Gamma_b}=(l',l'')_{\Gamma}$ and $(\psi^*(l'),E_{new})_{\Gamma_b}=0$.\\
 (3) \ In particular,  $\psi^*(E^*_{v,\Gamma})=E^*_{v,\Gamma_b}$ for every $v\in \mathcal{V}(\Gamma)$.\\
 (4) \ The induced map $\bar\psi^*:L'_{\Gamma}/L_{\Gamma}=H\to L'_{\Gamma_b}/L_{\Gamma_b}=H_{\Gamma_b}$ is an isomorhism, hence $[E^*_{v,\Gamma}]=[E^*_{v,\Gamma_b}]$ in $H\simeq H_{\Gamma_b}$.
 (Here we regard $H$ as $H^2(\partial \tilde{X})$ and $\bar{\psi^*}$ is the cohomological pullback.)
\end{properties}

The next lemma is proved in  \cite[Lemma 5.2.3]{NFiltlattice}.

\begin{lemma}\label{lem:sinv}
Consider the resolution graphs $\Gamma$ and $\Gamma_b$ as before. Then
  $\psi_*(s_{\bar{\psi^*}(h),\Gamma_{b}})=s_{h,\Gamma}$ 
  and $\psi^*(s_{h,\Gamma})=s_{\bar{\psi^*}(h), \Gamma_b}$
for any $h\in H=L'/L$.

In particular, the vertices 
$\{v\in \mathcal{V}(\Gamma_b): (E_v,s_{\bar{\psi^*}(h), \Gamma_b})\not=0\} $
are exactly the strict transforms of 
$\{v\in \mathcal{V}(\Gamma): (E_v,s_{h, \Gamma})\not=0\} $, that is,
the set of  multiplicities of arrows associated with 
$s_{h}$ (under the correspondence of Proposition \ref{prop:homproj}(3))
does not depend on the resolution. 
\end{lemma}

\begin{lemma}\label{lm:invchi}
For any $h\in H$, $\chi(s_h)$ does not depend on the  resolution $\Gamma$. 
Eg., in the case of $\Gamma$ and $\Gamma_b$,  
$\chi_{\Gamma_b}(s_{\bar{\psi^*}(h),\Gamma_{b}})=\chi_\Gamma(s_{h,\Gamma})$.
\end{lemma}

\begin{proof}
    If we apply \ref{prop:homproj} to the identity  (\ref{ZK-E}) we obtain
    $Z_{K,\Gamma_b}=\psi^*(Z_{K,\Gamma})-E_{new}$. This and  \ref{prop:homproj}(2) imply  $\chi_{\Gamma_b}(\psi^*(l'))=\chi_{\Gamma}(l')$ for any $l'\in L'_\Gamma$. 
    Then apply Lemma \ref{lem:sinv}. 
\end{proof}

\subsection{Cyclic quotient surface singularities}\label{s:cqs}\

\vspace{2mm}

One of the main objects  of this article is the  cyclic quotient singularity. In this section, we will review some general facts and notations that we will refer to throughout the text.
For more properties see eg. \cite{book_nemethi}.

\begin{definition}
    \label{def:cq}
    We say that a normal surface singularity $(X,o)$ is a cyclic quotient
if it satisfies any of the following equivalent characterizations:
\begin{enumerate} 
     \item $(X,0)$ is the quotient singularity of $(\C^2,0)$ by the cyclic group $\Z_n=\{\xi\in \C \ |\ \xi^n=1\}$, where the action is $\xi*(z_1,z_2)=(\xi z_1,\xi^q z_2)$ for some
     fixed $0<q<n$ with $\gcd(n,q)=1$.
    \item The minimal resolution graph $\Gamma_{min}$ is a bamboo (with all  genus decorations zero).
    \item \label{def:cq_toric} $(X,o)$ is the germ at the origin of $\mathrm{Spec}(\C[\sigdu\cap\Z^2])$, where $\sigdu$ is the real cone 
    $ \langle ( 1,0), (q, n)\rangle_{\R_{\ge 0}}\subset \R^2$. 
\end{enumerate}
\end{definition}
We use the notation $X_{n,q}$ for the cyclic quotient singularity determined by the pair of integers $(n,q)$. 

\bekezdes{\bf Arithmetical properties of  $\Gamma_{min}$.}\label{ss:gammamin}
(For more properties  see eg.  \cite{NemOSZ,book_nemethi}.)

To the set of positive integers $b_1,\dots,b_s$, we assign a rational number as the result of the extension of the negative (or Hirzebruch–Jung) continued fractions
     \[
        [[b_1,\dots,b_s]]:=b_1-\frac{1}{b_2-\frac{1}{\ddots-\frac{1}{b_s}}},
    \]
    provided that no division by $0$ occurs during the expansion. 
    Notice that if we further assume that  $b_1,\cdots,b_s\geq 2$ then no division by $0$ occurs. Moreover, every rational number greater than 1 admits a unique negative continued fraction expansion.
    
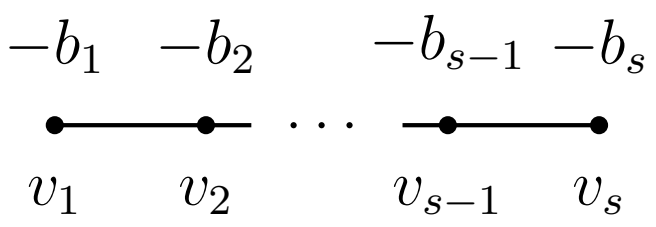
\begin{figure}[!h]
\begin{center}
\begin{tikzpicture}[scale=1]
    \coordinate (A) at (0,0);
    \coordinate (C) at (1.3,0);
    \coordinate (D) at (2.3,0);
    \coordinate (B) at (3.6,0);
    \draw[thick] (A) -- (C);
    \draw[thick] (D) -- (B);
    \filldraw (A) circle (1.5pt);
    \filldraw (B) circle (1.5pt);
    \filldraw (1,0) circle (1.5pt);
    \filldraw (2.6,0) circle (1.5pt);
    \node at (1.8,0) {$\dots$};
    \node[below] at (0,-0.2) {$v_1$};
    \node[below] at (1,-0.2) {$v_2$};
    \node[below] at (2.6,-0.2) {$v_{s-1}$};
    \node[below] at (3.6,-0.2) {$v_{s}$};
    \node[above] at (0,0.2) {$-b_1$};
    \node[above] at (1,0.2) {$-b_2$};
    \node[above] at (2.6,0.2) {$-b_{s-1}$};
    \node[above] at (3.6,0.2) {$-b_{s}$};
\end{tikzpicture}
\end{center}
\caption{The graph $\Gamma_{min}$}\label{fig:gammamin}
\end{figure}

Consider the pair $(n,q)$ with $0<q<n$ and $\gcd(n,q)=1$ and the negative continued fraction $n/q=[[b_1,\dots,b_s]]$ with $b_i\geq 2$. Then the graph $\Gamma_{min}$ shown by Figure \ref{fig:gammamin}
is the minimal resolution graph of $X_{n,q}$, where the vertices are denoted by $\{v_i\}_{i=1}^s$.

For any $1\leq i\leq j\leq s$ we consider the continued fraction $[[b_i,\dots,b_j]]=:n_{i,j}/q_{i,j}$ with $n_{i,j}>0$ and $\gcd(n_{i,j},q_{i,j})=1$. We also set the convention $n_{i,i-1}:=1$ and $n_{i,j}:=0$ for $j<i-1$. Then $n_{i,j}$ is exactly the determinant of the full subgraph generated by the vertices $v_i,\dots, v_j$, while $q_{i,j}=n_{i+1,j}$. In particular, $n=n_{1,s}$ and $q=n_{2,s}$. 

Since any identity has a symmetric version, we can define $q':=n_{1,s-1}$. Then, we get $[[b_s,\dots,b_1]]=n/q'$, moreover the following identity is satisfied,
with  $\tau:=n_{2,s-1}$:
\begin{equation}\label{eq:qq'}
 q\cdot q'=n\cdot \tau +1.  
\end{equation}

\bekezdes {\bf The toric perspective.}\label{ss:toric} \
The characterization (3) from Definition \ref{def:cq} says that $X_{n,q}$ can be realized as a toric variety associated with the polyhedral cone $\sig=\langle (0, 1), (n, -q)\rangle_{\R_{\ge 0}}\subset \R^2$ and the lattice $N=\Z^2$.

We can consider the minimal set of generators $P_0,\dots,P_{s+1}$ of $\sig\cap \Z^2$ by taking the lattice points on the compact boundary of the convex hull of $\sig\cap \Z^2$. Then these points satisfy the following linear recurrence relation:  $P_0=(0,1)$, $P_{s+1}=(n,-q)$ and
$$ P_{i-1}+P_{i+1}= b_i P_i \quad\mbox{for all} \quad 1\leq i\leq s.$$ 
Drawing rays through the origin and the points $P_0,\dots,P_{s+1}$
yields a regular (unimodular) subdivision of $\sigma$. The corresponding toric variety associated with this fan is exactly the minimal resolution
of $(X_{n,q},o)$ with irreducible exceptional divisors  $E_1,\dots,E_s$ corresponding to the rays going through the points $P_1,\dots,P_s$ respectively. Their self-intersection numbers 
are given by $-b_1,\dots,-b_s$, hence $n/q=[[b_1,\ldots, b_s]]$.

In the dual picture we have the lattice $M=\Z^2$ and the dual cone $\sigdu = \langle ( 1,0), (q, n)\rangle_{\R_{\ge 0}}\subset \R^2$. Similarly, one considers the minimal set of generators $Q_0,\dots,Q_{r+1}$ of $\sigdu\cap\, \Z^2$. If ordered in the right way, we get
$Q_0=(1,0),Q_{s+1}=(q,n)$ and the recurrence relation
\begin{equation}
    \label{eq:dualgen}
    Q_{j-1}+Q_{j+1}= a_j Q_j\quad\mbox{for all} \quad 1\leq j\leq r,
\end{equation} 
for some $a_j\in \Z_{>0}$. 
Then, the entries $\{a_j\}$ determine exactly the negative continued fraction $n/(n-q)=[[a_1,\dots,a_r]]$. They can be compared with $\{b_j\}$ by the Riemenschneider's point diagram, cf. \cite{book_riem}. This duality between the continued fractions, on the level of the induced singularities, is called the Riemenschneider duality.  

Notice that the invariant monomials from $\C[z_1,z_2]^{\Z_n}$ (of the action \ref{def:cq}(1)) correspond to the lattice points of  $\sigdu\cap \Z^2$. In particular, the dual cone $\sigdu$ is responsible for the local algebra  of $X_{n,q}$, while $\sig$ for the resolution graphs, hence for the topology of $X_{n,q}$.

\subsection{Proportionally modular numerical semigroups}\label{ss:PM} \

\vspace{2mm}

The second main object in our study is the proportionally modular numerical semigroup, a concept introduced by Rosales et al. in \cite{PMdef03}. In this section, we review the definition and the main properties/characterizations.  
For more detais we recomend the nice exposition of Rosales and Garc\'ia-S\'anchez \cite{book_nsgp}
and the articles \cite{PMdef03,Msgp05,PMgen08} and the references therein.

\begin{definition}\label{def:pm}
Let $c<a<b$ be positive integers. We denote by $S(a,b,c)$ the non-negative integer solutions of the Diophantine inequality
\begin{equation}\label{eq:deq}
 a x \mod b \leq c x.
\end{equation}
It turns out that $\Se=S(a,b,c)$ is  a numerical semigroup, it is  called \emph{proportionally modular numerical semigroup}. The integers  $a,b,c$ are  called the factor, modulus and the proportion, respectively. We say that $S(a,b,c)$ is a Diophantine representation of the corresponding  numerical semigroup. 

In the case $c=1$  we call  $S(a,b,1)$ a \emph{modular numerical semigroup}. 
\end{definition}

\begin{remark}
(a)    The condition $c<a<b$ is not restrictive. Indeed, 
    if $c\geq a$ then  $S(a,b,c)=\mathbb{N}$. Moreover, 
     $S(a,b,c)=S(a\mod b,b,c)$, see \cite[Remark 5.10]{book_nsgp}. 

(b) A semigroup $\mathcal{S}$ might have many different representations of type $S(a,b,c)$.
\end{remark}
The next result summarizes some of the different characterizations of proportionally modular numerical semigroups.

\begin{thm}\label{thm:eqv} 
    Let $\Se$ be a numerical semigroup. Then the followings are equivalent:
\begin{itemize}
    \item[(1)] \ $\Se$ is proportionally modular.
    \item[(2)] \ \cite{PMgen08} \ There is an arrangement of the minimal set of generators $g_1,\dots,g_p$
    such that the following hold:
    \begin{itemize}
        \item[(a)] $\gcd(g_i,g_{i+1})=1$ for all $i\in\{1,\dots,p-1\}$;
        \item [(b)] $g_{i-1}+g_{i+1}\equiv 0\mod{g_i}$\quad for all $i\in\{2,\dots,p-1\}$.
    \end{itemize}
    \item[(3)] \ \cite{art_pmquotient} \ $\Se$ can be expressed as $\frac{\langle \al_1,\al_2\rangle}{d}=\{k\in \mathbb{N}\,:\, dk\in \langle \alpha_1,\alpha_2\rangle\}$ for some $\al_1,\al_2$ and $d$ positive integers such that $\al_1$ and $\al_2$ are relatively prime. 
\end{itemize}    
\end{thm}

Motivated by characterization (2), we introduce the following terminology.

\begin{definition}\label{def:bamboo}
To every ordered sequence of positive integers $\{x_1,\dots,x_n\}$ we associate
its sequence of \emph{buds} $\{\tilde x_2,\dots,\tilde x_{n-1}\}$ defined by $\tilde{x}_{i}=(x_{i+1}+x_{i-1})/x_{i}$ for all $i\in\{2,\dots,n-1\}$.

We say that a sequence $\{x_1,\dots, x_n\}$ is a \emph{bamboo sequence} if $x_i>1$, $\gcd(x_1,\dots,x_n)=1$ and it has integral buds greater than $1$. 
\end{definition}

In particular, the minimal generating set of a proportionally modular numerical semigroup (different than $\mathbb{N}$) is a bamboo sequence. Moreover, the following properties of bamboo sequences are 
also immediate.

\begin{proposition}\label{prop:BS}
\begin{itemize}
    \item[(1)] If $x_1,\dots,x_n$ is a bamboo sequence then so is $x_n,\dots,x_1$.
    \item[(2)] Being a bamboo sequence is dependent on the order.
    \item[(3)] Every bamboo sequence is uniquely determined by its sequence of buds and the first two elements.
    \item[(4)] If $x_1,\dots,x_n$ is a bamboo sequence then $\gcd\{x_i,x_{i+1}\}=1$ for every $i$.
    \item[(5)]  There exists $i_0\in\{1,\ldots ,n\}$ such that  $x_1> x_2>\dots >x_{i_0}<\dots<x_{n-1}<x_n$.
\end{itemize}
\end{proposition}
\begin{definition}
    For a bamboo sequence $\{x_1,\dots,x_n\}$ we will associate the bud-fraction
    \[
    bf(x_1,x_2,\dots,x_n):=\Big[\Big[\frac{x_1+x_3}{x_2},\dots,\frac{x_{n-2}+x_{n}}{x_{n-1}}\Big]\Big]
    \]
    as the negative continued fraction of the buds.
\end{definition}

    Note that, by Definition \ref{def:bamboo}, the buds are always greater than 1, and hence the bud-fraction 
    completely characterizes the bud sequence. This, together with the previous result, 
    proves the following lemma.

\begin{lemma}
\label{lm:eq_bs}
    Two bamboo sequences are equal when their first two elements and their bud-fractions are equal.
\end{lemma}

\section{Seifert structures on cyclic quotient surface singularities}\label{s:SeifertCQS}

\subsection{Weighted homogeneous surface singularities}\label{ss:whss} \

\vspace{2mm}

A weighted homogeneous surface singularity is defined as the germ at the origin of an affine surface $X$ with a good and effective $\mathbb{C}^*$-action. This  means that its affine coordinate ring is $\mathbb{Z}_{\geq 0}$--graded, $R_X=\oplus_{\ell\geq 0} R_{X,\ell}$. 
Once an affine variety of dimension two is fixed (with a possible $\mathbb{C}^*$  action), 
then usually it admist a unique 
good and effective $\mathbb{C}^*$-action, the only exception is the case of 
a cyclic quotient singularity. This is the case what we will consider, cf. section \ref{ss:SeifertCQS}. 

Any  weighted homogeneous surface singularity with 
the fixed $\mathbb{C}^*$-action admits  a {\em canonical equivariant  resolution} $\pi:\widetilde X\to X$, whose dual resolution graph $\Gamma$ is a `star-shaped' graph with a central vertex $v_0$ and $d\ge 0$ legs (bamboo of vertices) connected to it, cf.  \cite{OW}. The canonical equivariant resolution equals  the minimal good resolution (i.e. only the central curve $E_0$ can have self-intersection number $-1$) unless $(X,0)$ is a cyclic quotient singularity. In the case of cyclic quotient singularities 
the graph of the canonical equivariant resolution is obtained from the minimal one by a sequence of blow ups, under the condition that it is still a bamboo. It will be our central object starting from  section \ref{ss:SeifertCQS}.

The $\mathbb{C}^*$-action induces an $S^1$--Seifert structure on the link $\Sigma$ of the singularity. In particular, $\Sigma$ is a negative definite Seifert 3-manifold characterized by its normalized Seifert invariants which will be denoted by $(-b_0;(\alpha_i,\omega_i)_{i=1}^d).$ (Here we also assumed that the $\Sigma$ is a rational homology sphere.)

The $i^{\mathrm{th}}$ leg is determined by the pair $(\alpha_i,\omega_i)$,
where $0<\omega_i <\alpha_i$ and $\gcd(\alpha_i,\omega_i)=1$. If it has $s_i$ vertices, say $v_{i1},\ldots, v_{is_i}$ ($v_{i1}$ is connected to the central vertex $v_0$),  their decorations 
$-b_{i1},\ldots, -b_{is_i}$ are determined by the negative continued fraction expansion
$$ \alpha_i/\omega_i=[[b_{i1},\ldots, b_{is_i}]] \ \  \ \ (b_{ij}\geq 2).$$ The central vertex $v_0$ corresponds to the central rational  curve $E_0$ with self-intersection number $-b_0$.
It is also useful to define $\omega_i'$ and $\tau_i$ by the equation
\begin{equation}\label{eq:w'}
\omega_i\cdot \omega_i'= \al_i\cdot \tau_i+1, \ \ \ \ \ \ 0< \omega_i'<\alpha_i.
\end{equation}
We introduce the notation 
$n^{\Gamma,i}_{t_1,t_2}$ for  the determinant of the bamboo subgraph generated by the vertices $v_{it_1},\dots,v_{it_2}$, for any $i\in \{1,\dots ,d\}$. Eg., 
 $\alpha_i=\det(\Gamma_i)=n^{\Gamma,i}_{1,s_i}$, the determinant of the $i^{th}$--leg $\Gamma_i$, $\omega_i=\det(\Gamma_i\setminus v_{i1})=n^{\Gamma,i}_{2,s_i}$,  $\omega_i'=\det(\Gamma_i\setminus v_{is_i})=n^{\Gamma,i}_{1, s_i-1}$, while $\tau_i=n^{\Gamma,i}_{2, s_i-1}$.

From the Seifert structure one also reads the orbifold Euler number
$e:=-b_0+\sum_i\omega_i/\alpha_i$. Then,  the negative definiteness of the intersection form is equivalent with  $e<0$. If $|H|$ denotes the order of the abelian group $H=H_1(\Sigma,\mathbb{Z})=L'/L$, and  $\mathfrak{o}$ is  the order of the class $[E^*_0]$ (or 
the generic $S^1$ Seifert--orbit) in $H$,  
then 
\begin{equation}\label{eq:sei2}
 |H|=\det(\Gamma)=\alpha_1\cdots\alpha_d|e| \ \ \mbox{and} \ \ \mathfrak{o}=\lcm(\al_1,\dots,\al_d)|e|.
\end{equation}
Furthermore, we have the following relations 
\begin{equation}\label{eq:relHwhs}
[E^*_{ij}]=[n^{\Gamma,i}_{j+1,s_i}E^*_{is_i}] \quad \mbox{and} \quad [E^*_0]=[\al_iE^*_{is_i}],
\end{equation}
For more details, see eg. \cite{Neumann,NemOSZ}.

\subsection{The canonical equivariant resolution graph  of $X_{n,q}$}\label{ss:SeifertCQS}\

\vspace{2mm}

Now, we return to the case of a cyclic quotient surface singularity $X_{n,q}$. As we have pointed out, the $\mathbb{C}^*$-action, or topologically, the Seifert structure on the link, is not unique. We can specify this  Seifert structure by choosing a canonical equivariant resolution graph $\Gamma$. This graph can be obtained by a sequence of   blow ups from  the minimal resolution graph $\Gamma_{min}$, under the condition that it remains  a bamboo and it has at most one vertex decorated by $(-1)$.  

If $\Gamma=\Gamma_{min}$ then $\Gamma$ has no $(-1)$ vertices, and the central vertex can be any of the vertices of $\Gamma_{min}$ (hence in this case $b_0\geq 2$). Otherwise, we necessarily will have a 
$(-1)$ vertex, and this vertex is declared to be the central vertex of $\Gamma$ (hence 
$b_0=1$). Eg., in the simplest case,
we blow up either an edge or one of the end-vertices of $\Gamma_{min}$.

In any case, the number of legs is $d\in \{0,1,2\}$. In $d=2$ case we write 
$(-b_0;(\alpha_1,\omega_1),(\alpha_2,\omega_2))$ for the Seifert invariants 
(if $d<2$ then we omit the corresponding Seifert pair, and/or we write
$\alpha_i=1$ and $\omega_i=0$ in the general formulae below).

\bekezdes{\bf Some arithmetical properties  of $\Gamma$.}\label{ss:arithGamma}

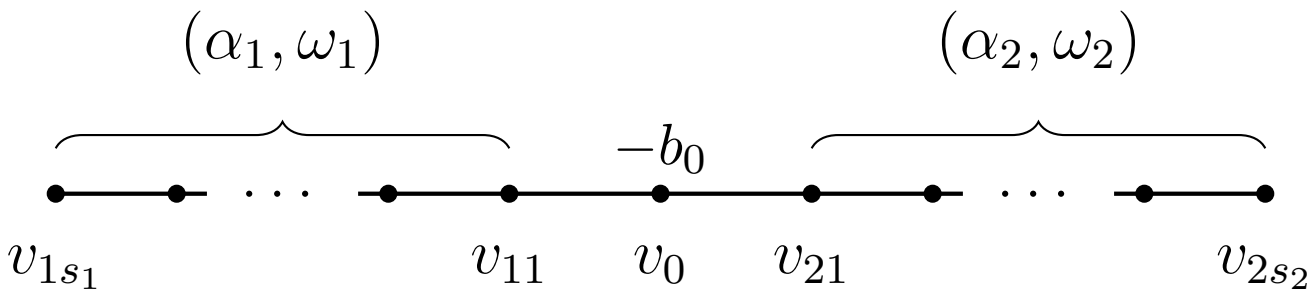
\begin{figure}[!h]
\begin{center}
\begin{tikzpicture}[scale=1]
    \coordinate (A) at (0,0);
    \coordinate (C) at (1,0);
    \coordinate (D) at (2,0);
    \coordinate (B) at (3,0);
    \draw[thick] (A) -- (C);
    \draw[thick] (D) -- (B);
    \filldraw (A) circle (1.5pt);
    \filldraw (B) circle (1.5pt);
    \filldraw (0.8,0) circle (1.5pt);
    \filldraw (2.2,0) circle (1.5pt);
    \node at (1.5,0) {$\dots$};
    \node[below] at (0,-0.2) {$v_{1 s_{1}}$};
    \node[below] at (3,-0.2) {$v_{11}$};
    \node at (1.5,1) {$(\alpha_{1},\omega_{1})$};
    \draw[decorate,decoration={brace,amplitude=5pt}] (0,0.3) -- (3,0.3);

    \coordinate (E) at (4,0);
    \filldraw (E) circle (1.5pt);
    \node[below] at (4,-0.2) {$v_{0}$};
    \draw[thick] (B) -- (E);
    \node at (4,0.3) {\small $-b_0$};

    \coordinate (F) at (5,0);
    \coordinate (H) at (6,0);
    \coordinate (I) at (7,0);
    \coordinate (J) at (8,0);
    \draw[thick] (E) -- (H);
    \draw[thick] (I) -- (J);
    \filldraw (F) circle (1.5pt);\filldraw (5.8,0) circle (1.5pt);
    \filldraw (7.2,0) circle (1.5pt);\filldraw (J) circle (1.5pt);
    \node[below] at (5,-0.2) {$v_{2 1}$};
    \node[below] at (8,-0.2) {$v_{2 s_{2}}$};
    \node at (6.5,1) {$(\alpha_{2},\omega_{2})$};
    \draw[decorate,decoration={brace,amplitude=5pt}] (5,0.3) -- (8,0.3);
    \node at (6.5,0) {$\dots$};
\end{tikzpicture}
\end{center}
\caption{The graph $\Gamma$}\label{fig:gamma}
\end{figure}

We introduce the following notations: the vertices corresponding to the two legs will be denoted by $\{v_{1j}\}_{j=1}^{s_1}$ and $\{v_{2j}\}_{j=1}^{s_2}$, as shown by Figure \ref{fig:gamma}.
We will write $E_0$ and $E_{ij}$ for the irreducible components corresponding to vertex $v_0$ and $v_{ij}$, respectively.  

Clearly,  $\det(\Gamma)=\det(\Gamma_{min})=n$. Moreover, by (\ref{eq:sei2}),  
\begin{equation}\label{eq:nGamma}
n=\det(\Gamma)=\alpha_1\alpha_2|e|, \ \ \mbox{where} \ \
e=-b_0+\omega_1/\al_1+\omega_2/\al_2. 
\end{equation}

Similarly to the case of $\Gamma_{min}$ (cf. section \ref{ss:gammamin}), we define in $\Gamma$ the integer 
\begin{equation}
    q_{\Gamma}:= \textrm{determinant of the bamboo connecting } v_{1,s_{1}-1} \textrm{ and } v_{2s_2}.
\end{equation}
In particular, if $\Gamma=\Gamma_{min}$ then  $q_{\Gamma}=q$. More generally,  the following property holds. 
\begin{lemma}\label{qGamma} \
$q_{\Gamma}\equiv q \mod n.$
\end{lemma}
\begin{proof} In the construction of $\Gamma$ from $\Gamma_{min}$ we use two kind of blow ups: blowing up an end vertex or one edge. 
If $\Gamma_2$ is obtained from $\Gamma_1$ via blow up $v_{1,s_1}$, or a newly created end vertex on this side, then $q_{\Gamma_2}=q_{\Gamma_1}+n$. Otherwise
$q_{\Gamma_2}=q_{\Gamma_1}$. 
\end{proof}

Consider the group $H=\Z_n$ associated with (any good resolution) $X_{n,q}$. Then, in terms of $\Gamma$, the following relations hold
(deduced similarly as (\ref{eq:relHwhs}) based on subsection  \ref{ss:gammamin}):
\begin{equation}\label{Gamma}
[E^*_{1s_1}]=q_{\Gamma}[E^*_{2s_2}] \quad \mbox{and} \quad [E^*_0]=\al_{2}[E^*_{2s_2}]=\al_{1}[E^*_{1s_1}]. 
\end{equation}    

\section{Numerical semigroups represented with cyc\-lic quotient surface singularities}\label{s:SgpCQS} 
\subsection{Motivation: representable semigroups and beyond}\

\vspace{2mm}

We say that a numerical semigroup $\Se$ is representable 
by a weighted homogeneous singularity $(X,o)$ with coordinate ring 
$R=\oplus _{\ell\geq 0} R_\ell$ if $\Se=\{\ell\,:\, R_\ell\not=0\}$.
If the link of the singularity is a rational homology sphere (as is the case here),
then, according to \cite{Pinkham} this identity can also be expressed topologically
in terms of the Seifert invariants $(-b_0;(\al_i,\omega_i)_{i=1}^d)$:
\begin{equation}\label{eq:repsgp}
\Se:=\Big\{\ell \in \mathbb{Z \ : \ }b_0\ell-\sum_{i=1}^d\Big\lceil \frac{\ell \omega_i}{\alpha_i}\Big\rceil\geq 0\Big\}.
\end{equation}
In particular,  any canonical equivariant resolution graph $\Gamma$ determines a semigroup
via (\ref{eq:repsgp}), which will be often denoted by $\Se_{\Gamma}$. We refer to $\Gamma$ (or $\mathcal{S}_\Gamma$)  as a representation of $\Se$. We note that usually a semigroup $\mathcal{S}$
might have many different representation  via such graphs.
(However, in certain  cases there are `canonical' representations,
see \cite{art_sf,art_lb}.)

This article deals with semigroups represented by 
the canonical equivariant resolution graphs  $\Gamma$
associated with a chosen Seifert structure on a cyclic quotient surface singularity, with 
 Seifert invariants $(-b_0;(\al_1,\w_1),(\al_2,\w_2))$. 

\begin{remark}\label{rmk:b0=1}
It is immediate that if $b_0\geq 2$, then the numerical semigroup $\Se_{\Gamma}$ equals $\mathbb{N}$. Hence, in the sequel we will always assume that $b_0=1$, that is $\Gamma \neq \Gamma_{min}$. 
\end{remark}

\subsection{The characterization theorem}\

\vspace{2mm}

In this subsection, we prove one of the main results of this article: the semigroups associated with Seifert structures on cyclic quotient singularities are exactly the proportionally modular numerical semigroups. Before we state and prove the theorem, let us define the following intermediate concept. 
\begin{definition}
    Let $v_i=(p_i,q_i)\in\Z^2_{> 0}$, $i\in\{1,2\}$ be two linearly independent vectors.
    We define  the \emph{cone projection semigroup} $\Se(v_1,v_2)$
    as the projection to the $x$-axis of the affine semigroup consisting of the lattice points in  the cone generated by $v_1,v_2$.
\end{definition}

If $v_1, v_2$ is ordered in such a way that $\frac{q_1}{p_1}>\frac{q_2}{p_2}$, the 
cone projection semigroup can be written as
\begin{equation}\label{cp:canonic} 
\begin{split}
\cp{p_1}{q_1}{p_2}{q_2}&=\Big\lbrace
x\in\Z_{\geq 0}:\exists (x,y)\in\Z_{\geq 0}^2 \ \ \mbox{with} \ \ \frac{q_1}{p_1}x\geq y\geq\frac{q_2}{p_2}x \Big\rbrace\\  
    &=\Big\lbrace x\in\Z_{\geq 0}:\fl{\frac{q_1}{p_1}x}\geq \cl{\frac{q_2}{p_2}x}\Big\rbrace.
\end{split}    
\end{equation}

\begin{thm}
    \label{thm:equivalence}
    Let $\Se$ be a numerical semigroup, Then  the following facts are equivalent:
    \begin{enumerate}[label=(\alph*)]
        \item\label{pm} $\Se$ is proportionally modular;
        \item\label{cp} $\Se$ is a cone projection semigroup;
        \item\label{q2} $\Se$ is the quotient of an embedding dimension $2$ numerical semigroup;
        \item\label{cq} $\Se$ is representable by (the $\mathbb{C}^*$ action of) a cyclic quotient singularity.
    \end{enumerate}
\end{thm}
Notice that, by Remark \ref{rmk:b0=1}, for $\Se=\Na$ the statement is trivial, so in the following we will assume that $\Se\neq\Na$.

\bekezdes {\it Proof of (a)$\Leftrightarrow$(b).}

    Let $S=S(a,b,c)$ be a Diophantine representation of a proportionally modular numerical semigroup. As in section \ref{ss:PM}, we assume  $c<a<b$. 
    Then (\ref{eq:deq}) is equivalent to  
        \[
   S(a,b,c)=\{x\in \Z_{\geq 0}\, :\,      0\leq ax-by\leq cx\ \ \mbox{for some $y\in\Z_{\geq 0}$}\}. 
        \]
         This  can be arranged as 
    \begin{equation}
        \label{eq:pm_ineq}
                   S(a,b,c)=\{x\in\Z_{\ge0}: \exists y\in\Z_{\ge0} \  \ \mbox{with} \ \ \frac{a}{b}x\geq y \geq \frac{a-c}{b}x\}.
    \end{equation}
 Hence,  $S(a,b,c)$ is the cone projection semigroup
 $\cp{b}{a}{b}{a-c}$. 

    Conversely, note that changing the length of the generating lattice 
    vectors $v_1,v_2$ does not change the underlying cone, so $S(v_1,v_2)=S(k_1 v_1,k_2 v_2)$ for every $k_1,k_2\in \Q$ such 
    that $k_1 v_1, k_2 v_2\in \Z^2_{\ge 0}$. Using this property, we can write our cone projection semigroup in the form of
    $
    \cp{p_1}{q_1}{p_2}{q_2}=\cp{p}{\frac{p}{p_1}q_1}{p}{\frac{p}{p_2}q_2},
    $
    where $p$ is the least common multiple of $p_1$ and $p_2$.
    From this we can  read the Diophantine representation
    \[
     \cp{p_1}{q_1}{p_2}{q_2}=S\Big(p\frac{q_1}{p_1},p,p\Big(\frac{q_1}{p_1}-\frac{q_2}{p_2}\Big)\Big).
    \]

\bekezdes {\it Proof of (b)$\Leftarrow$(c).}

Let $\langle n_1,n_2\rangle/d$ be  a numerical semigroup, where $n_i\in \Z_{> 1}$, $d\in \Z_{>0}$, $\gcd(n_1,n_2)=1$. We can assume that $\gcd(n_1,d)=\gcd(n_2,d)=1$, otherwise the quotient can be simplified by common factors. 

We will directly prove that $\langle n_1,n_2\rangle/d=S((n_1,u),(n_2,v))$, where $u$ and $v$ are determined by the equation $n_1v-n_2u=d$. (Notice that in this case we will have $v/n_2>u/n_1$.)
    
    Let $\ell\in\langle n_1,n_2\rangle/d$.
    Then there exist non-negative integers $x,y$
    such that $d\ell=x n_1+y n_2$. Moreover, we can write
    \[
    n_2(xu+yv)=(xn_1 +y n_2)v-x(n_1v-n_2u)=d(\ell v-x).
    \]
    Since ${\rm gcd}(n_2,d)=1$,  $xu+yv\equiv 0 \mod d$. Hence
    \[
    \frac{x}{d}(n_1,u)+\frac{y}{d}(n_2,v)=\left(\ell,\frac{xu+yv}{d}\right)\in\langle(n_1,u),(n_2,v)\rangle\cap\Z^2_{\geq 0},
    \]
    which proves $\ell\in S((n_1,u),(n_2,v))$.
    
    For the opposite inclusion, 
    let $\ell\in S((n_1,u),(n_2,v))$. This means that there exists $\ell'\in\Z_{\geq0}$ and $r_1,r_2\in\Q_{> 0}$, such that
    \[
    \left(
        \begin{array}{c c}
            n_1 &n_2 \\
            u & v\\
        \end{array}
    \right)
      \left(
        \begin{array}{c}
            r_1\\
            r_2
        \end{array}
    \right)
    =
      \left(
        \begin{array}{c}
            \ell\\
            \ell'
        \end{array}
    \right).
    \]
    Then  $r_1=(v\ell-n_2\ell')/d>0$ and $r_2=(-u\ell+n_1\ell')/d>0$,
    hence 
    \[
    \ell=\frac{(v\ell-n_2\ell')n_1+(-u\ell+n_1\ell')n_2}{d}\in\frac{\langle n_1, n_2 \rangle}{d}.
    \]

\bekezdes {\it Proof of (b)$\Rightarrow$(c).}\label{bek:4.2.7}

[Before we start the proof let us make an observation. Looking at the proof
(b)$\Leftarrow$(c) and the correspondence of $S((n_1,u),(n_2,v))$ with 
$\frac{\langle n_1, n_2 \rangle}{d}$, we might think, that the very same argument holds if we write $S(v_1,v_2)$ as $S((n_1,u),(n_2,v))$.
However, in this way we cannot guarantee   ${\rm gcd}(n_1,n_2)=1$.]

Consider a cone projection semigroup $S(v_1,v_2)$, where 
     $v_1=(p_1,q_1),\ v_2=(p_2,q_2)$  and $\frac{q_1}{p_1}>\frac{q_2}{p_2}$.
    Then the identity (\ref{cp:canonic}) is equivalent to 
    \begin{equation}\label{eq:cprep}
    S(v_1,v_2)=\Big\lbrace{x\in\Z_{\geq 0}: q_1 x-p_1\cdot\cl{\frac{q_2}{p_2}x}\geq 0}\Big\rbrace.
    \end{equation}
    If $q_2\geq p_2$ then the inequality can be modified to $(q_1-p_1 t)x-p_1\cdot\lceil r x/p_2\rceil$ where $q_2=p_2\cdot t +r$ for some integers $t\geq 1$ and $0\leq r<p_2$. 
    Hence, we may assume that  $q_2<p_2$ in (\ref{eq:cprep}).

    Then, comparing (\ref{eq:cprep}) with (\ref{eq:repsgp}), we observe that $S(v_1,v_2)$ can be represented with a graph $\Gamma$ defined by the Seifert invariants $(-q_1,p_1\times(p_2,q_2))$ ($p_1$ number of legs of the same $(p_2,q_2)$-type).  
    By \cite[Lemma 5.1.5]{art_lb}, we can replace  the Seifert invariant 
    $(p_2,q_2)$
    of  $p_1 -1$ legs  to Seifert invariant  $(\al,\w)$ such that $\gcd(p_2,\al)=1, \gcd(p_1-1,\al)=1$ and the underlying semigroup does not change. For this new graph,  with Seifert invariants $(-q_1,(p_2,q_2),(p_1-1)\times(\al,\w))$,  \cite[Theorem 5.1.1]{art_lb} can be applied and tells us that
    \[
    S(v_1,v_2)=\frac{\langle p_2\al,\al,(p_1-1)p_2 \rangle}{\oo}=\frac{\langle \al,(p_1-1)p_2 \rangle}{\oo},
    \]
    where $\oo=p_2 q_1\al- q_2\al-(p_1-1)p_2\w$. 

\bekezdes {\it Proof of (c)$\Leftrightarrow$(d).}

Let $\Se=\langle n_1, n_2\rangle/d$ be an embedding dimension $2$ quotient numerical semigroup,
where $\gcd(n_1,n_2)=1$. We assume that $\Se\neq\Na,$ hence $d\notin \langle n_1, n_2\rangle$. 
The semigroup $\langle n_1, n_2\rangle$  admits a representation with a graph $\Gamma$ associated with the Seifert invariants $(-1,(n_1,\w_1),(n_2,\w_2))$, where $0<\w_1<n_1,0<\w_2<n_2$ satisfy the Diophantine equation $n_1n_2-\w_1 n_2-\w_2 n_1=1$, see \cite[section 3.2]{art_lb}.
Furthermore, \cite{art_lb}[Lemma 3.3.1] proves that its quotient semigroup $\Se$ is representable by a graph $\Gamma^{(d)}$ with non-normalized Seifert invariants
$(-d,(n_1,d w_1),(n_2,d w_2))$, which is clearly a canonical resolution graph of a cyclic quotient singularity. 

Now,let $X_{n,q}$ be a cyclic quotient singularity and its fixed Seifert structure represented by the graph $\Gamma$ defined by the Seifert
invariants $(-1;(\al_1,\w_1), (\al_2,\ \w_2))$. 
We may assume that  $\al_1$ and $\al_2$ are relatively prime integers, 
otherwise we perform a similar replacement as in  the previous 
proof in paragraph \ref{bek:4.2.7}, based on 
\cite[Lemma 5.1.5]{art_lb}.

Then, following  \cite{art_lb}[Theorem 5.1.1], the associated numerical semigroup $\Se_{\Gamma}$ can be expressed as  
\[
\Se_{\Gamma}=\frac{\langle \al_1\al_2,\al_1,\al_2\rangle}{\oo}=\frac{\langle \al_1,\al_2\rangle}{\oo}.
\]

\begin{remark}
Note that  (a)$\Leftrightarrow$(c) was already proved  in 
\cite{art_pmquotient}, see Theorem \ref{thm:eqv} here. Our proof is very different, it is based on the toric geometry and geometry of weighted homogeneous singularities (or properties of Seifert 3-manifolds).

The use of the singularity theory allows us to use deep results, and 
obtain concrete formulae for several numerical invariants 
(genus, Frobenius number) which by combinatorial tools were not feasible. 
In fact, this is one of the main messages of the  article.

 By the above equivalences we wish to highlight that all these 
four categories of semigroups are basically guided by 
the toric geometry of  two-dimensional cones
(though not all of them were defined and treated according to this).

\end{remark}

\subsection{ $(a)\Leftrightarrow(d)$ revisited: 
Diophantine representations versus  $\Gamma$-representations.}\label{ss:DiophrepSeifert}\

\vspace{2mm}

Let us make more precise the correspondence $(a)\Leftrightarrow(d)$ of Theorem \ref{thm:equivalence}. More concretely, we provide a precise correspondence between possible 
Diophantine representations and possible representations via  canonical equivariant resolution graphs.

Notice that the presentation (\ref{eq:pm_ineq}) of a proportionally modular numerical semigroup with Diophantine representation $S(a,b,c)$ can be written  as 
\[
S(a,b,c)=\Big\{x\in\Z_{\geq0}:\fl{\frac{a}{b}x}\geq\cl{\frac{a-c}{b}x}\Big\}.
\]
On the other hand, $\Se_{\Gamma}$ associated with the Seifert invariants $(-1;(\al_1,\w_1),(\al_2,\w_2))$ is expressed as 
\[
\Se_{\Gamma}=\Big\{x\in\Z_{\geq 0}:\fl{\frac{\al_1-\w_1}{\al_1}x}\geq\cl{\frac{w_2}{\al_2}x}\}.
\]
Comparing the above two identities, $S(a,b,c)=\mathcal{S}_\Gamma$ 
implies the following identifications.
\begin{proposition}
\label{pr:sf_to_dioph} (a) If  $\Gamma$ is associated with the Seifert invariants 
 $(-1;(\al_1,\w_1),(\al_2,\w_2))$ then the triple  $(a,b,c)$ of the 
 Diophantine representation is given by 
    \[
    (a,b,c)=(\al(1-\frac{w_1}{\al_1}),\al,\oo),
    \]
    where $\alpha={\rm lcm}(\al_1,\al_2)$ and $\oo=\al(1-\frac{w_1}{\al_1}-\frac{w_2}{\al_2})$, cf. (\ref{eq:sei2}).

    (b) Conversely, the Seifert invariants in terms of $(a,b,c)$ are 
\begin{equation}\label{eq:dioph_to_sf}
(\al_1,\w_1)=\left(\frac{b}{{\rm gcd}(b,b-a)},\frac{b-a}{{\rm gcd}(b,b-a)}\right)\quad \mbox{and} \quad
(\al_2,\w_2)=\left(\frac{b}{{\rm gcd}(b,a-c)},\frac{a-c}{{\rm gcd}(b,a-c)}\right).   
\end{equation}
\end{proposition}

Note that, the above Proposition \ref{pr:sf_to_dioph} provides  a direct connection between Diophantine representations and `geometric' representations associated with a proportionally modular numerical semigroup $\Se$. However, neither this Proposition, nor Theorem \ref{thm:equivalence} 
(by reproving the result of \cite{art_pmquotient} and showing the representability of $\Se$)
give us a connection between the semigroup's generators and the representation $\Gamma$.
The set of minimal generators of $\Se$ is characterized by \cite{PMgen08} (cf. Theorem \ref{thm:eqv}(2))
(based on combinatorial thoughts, but not realizing the toric correspondence).

In the next subsection, we will present a conceptual bridge connecting 
the toric setting from section \ref{ss:toric} and the  set of generators (including the toric
characterization of the minimal set of generators).

\subsection{Toric representations and generators}

\bekezdes {\bf Generators of $\Se_\Gamma$ via toric geometry.}\

Let $\Gamma$ be the 
canonical equivariant resolution graph associated with $\mathbb{C}^*$ action on  a cyclic quotient singularity $X_{n,q}$, 
let $(-1,(\al_1,\w_1),(\al_2,\w_2))$ be the 
Seifert invariants, and  let $\Se_{\Gamma}$ be the corresponding semigroup.
We adopt the notation from subsection \ref{ss:toric}. 

Recall that $\Se_{\Gamma}$ consists of the $E_0$-coefficients of the elements of the analytic semigroup  $\Se_{an}$ (cf. \cite[Lemma 3.2.17]{art_sf}).
Recall also  (cf. Example \ref{ss:ratsing}) that $\Se_{an}=\Se'_0$, hence it is topological. This (or the analytic interpretation of $\Se_\Gamma=\{\ell: R_\ell\not=0\}$) implies that $\Se_\Gamma$ consists of 
the $E_0$-multiplicities of the functions of $\C[z_1,z_2]^{\Z_n}$. In particular, the elements and the generators of this semigroup can be interpreted using the toric setting as follows.  

Recall that such a $\Gamma$ is obtained from the  minimal resolution graph  
$\Gamma_{min}$ by performing a sequence of blow ups. In the toric setting, each blow up corresponds to a fan refinement, that is, inserting a new ray between two adjacent ones. Such refinements do not alter the original pair of cones $(\sigma, \sigma^\vee)$; they only subdivide $\sigma$ into smaller subcones while preserving the same linear span in 
$N_{\mathbb{R}}$ and $M_{\mathbb{R}}$. For further details regarding these concepts in toric geometry, see eg. \cite{book_fulton}.

We consider the generators $\{Q_i\}_{i=0}^{r+1}$ of the monoid $\sigma^\vee\cap\ZZ^2$, and the minimal resolution graph $\Gamma_{min}$ of $X_{n,q}$ with irreducible exceptional divisors $\{E_i\}_{i=1}^s$ as in Figure \ref{fig:gammamin}. 
Then the components of the vector $Q_i:=(m_i^1, m_i^0)$ determine a multiplicity system $\{m^j_i\}_{j=0}^{s+1}$ on $\Gamma_{min}$: $m_i^0$ serves as the multiplicity of an arrow supported on $E_1$, $m_i^1$ is the multiplicity of $E_1$ and the others are determined by the identities $m_i^{j-1}+m_i^{j+1}=b_j\cdot m_i^j$. Note that $m_i^{s+1}$ will be the multiplicity of an arrow supported on $E_s$. In this way, $\Gamma_{min}$ with this multiplicity system is the minimal embedded resolution graph of the invariant monomial generator from $\C[z_1,z_2]^{\Z_n}$ corresponding to $Q_i$ via the algebra  isomorphism $\C[z_1,z_2]^{\Z_n}\cong \C[\sigma^\vee\cap\ZZ]$, cf. \cite[2.3.5]{book_nemethi}. 

On the other hand, with the above construction one can check that if $P_j=(u,v)$ is the vector corresponding to $E_j$ ($t\in \{1,\dots,s\}$) in the minimal regular subdivision of $\sigma$, then the corresponding multiplicity $m^j_i$ can be given by the `projection' of the vector $Q_i$ to $P_j$, that is,
\begin{equation}\label{eq:proj}
    m^j_i=(m_i^1, m_i^0)\cdot(u,v)=m_i^1u+m_i^0v.
\end{equation}

Now, we claim that the same is true for $\Gamma$ as well. Indeed, if we blow up $\Gamma_{min}$ at an edge between the vertices $v_k$ and $v_{k+1}$, the mutiplicity system of $Q_i$ is stable except for the new $(-1)$-vertex $v_{new}$, where it will be $m^{new}_i:=m^k_i+m^{k+1}_i$. On the other hand, in the corresponding subdivision of $\sigma$ a new ray appears, which will be given by $P_{new}=(u_k+u_{k+1},v_k+v_{k+1})$. Thus, (\ref{eq:proj}) is also true for $m^{new}_i$. This, by the construction of $\Gamma$, deduces our claim.  

Assume that $E_0$ corresponds to the  primitive lattice vector $P = (u,v) \in \sigma \cap \ZZ^2$. With the above discussion, we have just verified that $\Se_{\Gamma}$ is generated by the elements $g_i:=(u,v)\cdot Q_i$ for all $i\in\{0,\dots,r+1\}$. Furthermore, by (\ref{eq:dualgen}) we have $g_{i-1}+g_{i+1}=a_i g_i$ for all $i\in\{1,\dots,r\}$. This provides  a (not necessarily minimal)
generating system of $\Se_\Gamma$. We refer to this ordered system of generators as the \emph{toric generators} associated with $\Gamma$ and we use the notation  
\[
G_{tor}(\Gamma):=\{g_0,\dots,g_{r+1}\}.
\]

\begin{ex}
Consider the following canonical equivariant resolution graph
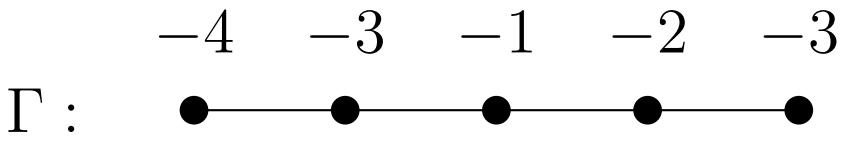
\begin{center}
\begin{tikzpicture}
    \draw (-3,0) node {$\Gamma:$};
    \draw (-2,0.5) node {$-4$};
    \draw  (-1,0.5) node {$-3$};
    \draw  (0,0.5) node {$-1$};
    \draw  (1,0.5) node {$-2$};
    \draw  (2,0.5) node {$-3$};
    \foreach \i in {-2,...,2}
    {\draw[fill=black] (\i,0) circle(2.5pt); }
    \foreach \i in {-2,...,1}
    {\draw (\i,0)--(\i+1,0); }      
\end{tikzpicture}
\end{center}
Then $\Gamma_{min}$ consists of a single vertex with decoration $-2$,
hence $(n,q)=(2,1)$. Following the blow ups constructing $\Gamma$ from $\Gamma_{min}$, 
one constructs the vector $(u,v)=(11,-3)$ corresponding to $E_0$. Since $\sigdu\cap\Z^2=\langle(1,0),(1,1),(1,2)\rangle$, we get that $G_{tor}(\Gamma)=\{11,8,5\}$.

\end{ex}
\begin{lemma} {\bf (Properties of the toric generators)}
\label{lm:prop_tgen}
Let $\Gamma$ and $\Se_{\Gamma}$ be fixed, and $P=(u,v)$ corresponds to $E_0$. Then 
\begin{itemize}
    \item[(1)]  $G_{tor}(\Gamma)=\{g_0, \ldots , g_{r+1}\}$ is a 
      bamboo sequence with its sequence of buds $\{a_1,\dots,a_r\}$.  
    The bud fraction is $n/(n-q)$;
    \item[(2)] $g_0=u,g_1=u+v$;
    \item[(3)] $g_0=\al_1,g_{r+1}=\al_2$.
\end{itemize}
\end{lemma}
\begin{proof}
   (1) follows from the  construction. For (2), observe that the first two generators of $\sigdu\cap\Z^2$ are $Q_0=(1,0)$ and $Q_1=(1,1)$. For (3), note that $(\al_1,\w_1)$ characterizes the fan between  
   $(u,v)$ and $(0,1)$, while $(\al_2,\w_2)$ the fan connecting $(u,v)$ and $(n,-q)$. Hence, we have
   \begin{equation*}
   \label{eq:uv_from_sf}
         \al_1=\Big\vert\det
    \left(\begin{tabular}{cc}
         0 & $1$ \\
         $u$ & $v$
    \end{tabular}\right)\Big\vert=u\text{ and }
    \al_2=\Big\vert\det
    \left(\begin{tabular}{cc}
         $u$ & $v$ \\
         $n$ & $-q$
    \end{tabular}\right)\Big\vert=uq+nv.
    \end{equation*}
    Then (2) implies $g_0=u=\al_1$, and $g_{r+1}=(u,v)\cdot(q,n)=uq+nv=\al_2$.
\end{proof}
A very useful consequence of the previous result is the following.
\begin{cor}
    \label{cor:uv_from_sf}
    For any $\Gamma$ with  Seifert invariants $(-1;(\al_1,\w_1),(\al_2,\w_2))$, one has 
    \[
    (u,v)=\Big(\al_1,\frac{\al_2-q\al_1}{n}\Big).
    \]
\end{cor}

\bekezdes {\bf Toric representations of a proportionally modular numerical semigroup.}

Let us fix  a proportionally modular numerical semigroup $\Se$. 
Then by Theorem \ref{thm:eqv} it admits a  bamboo sequence of generators.

We claim that for any non necessarily minimal bamboo sequence of generators $\{g'_0,\dots,g'_{r'+1}\}$ 
there exists a unique representation $\Gamma_{tor}$ satisfying
\[
G_{tor}(\Gamma_{tor})=\{g'_0,\dots,g'_{r'+1}\}.
\]
Indeed, we define $(n,q)$ such that the bud-fraction $bf(g'_0,\dots,g'_{r'+1})=n/(n-q)$. This provides us with the ambient singularity $X_{n,q}$ and we consider its minimal resolution graph $(\Gamma_{tor})_{min}$. Then we set the lattice point $(u_{tor},v_{tor}):=(g'_0,g_1'-g_0')$ to  establish the blowing up process, which constructs the canonical equivariant resolution graph $\Gamma_{tor}$ from $(\Gamma_{tor})_{min}$. By Lemma \ref{lm:prop_tgen}, the first two elements of $G_{tor}(\Gamma_{tor})$ are exactly $g'_0,g'_1$ and the sequence has the same bud fraction as $\{g'_0,\dots,g'_{r'+1}\}$. Hence, by Lemma \ref{lm:eq_bs} the claim is proved.

\begin{definition}
    We say that  $\Gamma_{tor}$ is the \emph{toric representation} of the generating system $g'_0,\dots,g'_{r+1}$ and we will refer to it as  $\Gamma_{tor}(g'_0,\dots,g'_{r+1})$.
\end{definition}

\begin{ex}\label{ex:4.4.8}

    Let $\Se$ be the proportional numerical semigroup (taken from \cite[Example 5.36]{book_nsgp}) 
    generated by the bamboo sequence
    $ 21,8,11,25,39$. Then the sequence of buds is
    \[
    \Big(\frac{21+11}{8},\frac{8+25}{11},\frac{11+39}{25}\Big)=(4,3,2)
    \]
   with bud-fraction $[[4,3,2]]=18/5$, hence $n=18$ and $q=18-5=13$.
   The regular subdivision of
    $\sigma=\langle(0,1),(18,-13)\rangle$ which includes the ray going trough $(u,v):=(21,8-21)=(21,-13)$
    introduces the new rays going trough the lattice points
    \[
    \small{
(0,1),\underbrace{(1,0)}_2,\underbrace{(2,-1)}_3,\underbrace{(5,-3)}_3,\underbrace{(13,-8)}_2,
    \underbrace{(21,-13)}_1,\underbrace{(8,-5)}_3,\underbrace{(3,-2)}_5,\underbrace{(7,-5)}_3,(18,-13),}
    \]
    where under each vector we have written the absolute value of the self-intersection number of the corresponding irreducible divisor. 
    
    Hence $\Gamma_{tor}(21,8,11,25,39)$ has the following shape 
    \begin{center}
\begin{tikzpicture}
    \draw  (1,0.5) node {$-2$};
    \draw  (2,0.5) node {$-3$};
    \draw  (3,0.5) node {$-3$};
    \draw  (4,0.5) node {$-2$};
    \draw (5,0.5) node {$-1$};
    \draw  (6,0.5) node {$-3$};
    \draw  (7,0.5) node {$-5$};
    \draw  (8,0.5) node {$-3$};
    \foreach \i in {1,...,8}
    {\draw[fill=black] (\i,0) circle(2.5pt); }
    \foreach \i in {1,...,7}
    {\draw (\i,0)--(\i+1,0); }      
\end{tikzpicture}
.
\end{center}
\end{ex}
\begin{lemma}
\label{lm:prop_trep}
    Let  $g'_0,\dots,g'_{r+1}$ be a bamboo sequence generating the proportionally modular numerical semigroup $\Se$
    and $\Gamma_{tor}(g'_0,\dots,g'_{r+1})$ its associated toric representation.
    Then one has the following properties:
   \begin{itemize}
        \item $(u,v)=(g'_0,g'_1-g'_0)$;
       \item $\al_1= g'_0,\,\w_1=g'_0- (g'_1)^{-1}\mod{g'_0}$;
       \item $\al_2=g'_{r+1},\,\w_2= g'_{r+1}-(g'_r)^{-1}\mod g'_{r+1}$.
    \end{itemize}
\end{lemma}
\begin{proof}
The first property  follows from  the construction of the toric representation.
We apply Lemma \ref{lm:prop_tgen} to get $\al_1=g'_0$ and $\al_2=g'_{r+1}$.
The continued fraction that connects $(u,v)=(g'_0,g'_1-g'_0)$ and $(0,1)$ is  exactly $\al_1/\w_1$, and $\w_1(g'_0,g'_1-g'_0)+(0,1)\in\al_1 \Z^2$. This implies 
    $\w_1=g'_0- (g'_1)^{-1}\mod{g'_0}$, since $\al_1=g_0'$.
The second invariant $\w_2$ can be calculated analogously, or by reversing the order of the vertices in the graph $\Gamma_{tor}$. (The last method reverses the system of toric 
 generators, chooses the pair $(n,q')$ where $q\cdot q'\equiv 1 \mod n$, but the Seifert invariants do not change, only their order).
\end{proof}

In Example \ref{ex:4.4.8} we found the toric picture via the cone $\sigma$. 
Let us exemplify a parallel method based on the cone $\sigdu$.

The point is, 
that the minimal generating set of $\sigdu\cap\Z^2$ has the same `bud sequence' as $\Se$. 
Thus, from this
bud sequence of the semigroup and the first two  generators of 
$\sigdu\cap\Z^2$ (namely from  $(1,0),(1,1)$)
one can recover all the generators of $\sigdu\cap\Z^2$, hence $\sigdu$ itself.

\begin{ex}
Let $\Se$ be the numerical semigroup generated by  $4,5,6$.
The bud sequence is $\{2\}$. 
From the bud sequence $\{2\}$ and from the first two generators 
$(1,0),(1,1)$ we recover $\sigdu$. Indeed, in this case 
we deduce that there exists exactly one more generator, namely  $2\cdot(1,1)-(1,0)=(1,2)$, and $\sigdu\cap\Z^2=\langle (1,0), (1,2)\rangle$.
Hence $q=1,n=2$.
We also obtain
that $(u,v)=(4,5-4)=(4,1)$  (use Lemma \ref{lm:prop_tgen}). The regular subdivision of $\sig$, which includes
the ray going trough $(4,1)$,  can be seen in Figure \ref{fig:regdiv}.
\begin{figure}[h!]
    \begin{minipage}{0.6\textwidth}
        \resizebox{\linewidth}{!}{
            \begin{tikzpicture}
                \draw (-1,1) node {$\sigma:$};
                \draw[ very thick] (0,0) -- (0,4);
                \filldraw[black] (0,2) circle (2pt) node[anchor=south]{$(0,1)$};
                \filldraw[black] (2,2) circle (2pt) node[anchor=south]{$E_{1,3}(1,1)$};
                \draw [densely dotted] (0,0) -- (4,4);
                \filldraw[black] (4,2) circle (2pt) node[anchor=south]{$E_{1,2}(2,1)$};
                \draw [densely dotted] (0,0) -- (8,4);
                \filldraw[black] (6,2) circle (2pt) node[anchor=south]{$E_{1,1}(3,1)$};
                \draw [densely dotted] (0,0) -- (8,8/3);
                \filldraw[black] (8,2) circle (2pt) node[anchor=south]{$E_0(4,1)$};
                \draw [densely dotted] (0,0) -- (8,2);
                \draw[very thin] (0,0)--(8,0);
                \filldraw[black] (2,0) circle (2pt) node[anchor= south west]{$E_{2,1}(1,0)$};
                \draw[very thick] (0,0)--(4,-2);
                \filldraw (4,-2) circle (2pt) node[anchor=south west]{$(2,-1)$};
            \end{tikzpicture}        
        }
    \end{minipage}
    \begin{minipage}{0.35\textwidth}
        \resizebox{\linewidth}{!}{
            \begin{tikzpicture}
                \draw (-1,1) node {$\sigma^{\vee}:$};
                \draw[very thin] (0,0)--(0,4);
                \draw[very thick] (0,0) -- (2,4);
                \filldraw[black] (2,4) circle (2pt) node[anchor=south]{$(1,2)$};
                 \draw[very thin] (0,0) -- (2,2);
                \filldraw[black] (2,2) circle (2pt) node[anchor=south]{$(1,1)$};
                \draw[very thick] (0,0) -- (4,0);
                \filldraw[black] (2,0) circle (2pt) node[anchor=south]{$(1,0)$};
                \draw(-1,-2) node[anchor=west] {$(4,1)\cdot\langle(1,0),(1,1),(1,2)\rangle=\langle4,5,6\rangle$};
            \end{tikzpicture}
        }    
    \end{minipage}
\caption{The toric representation of $\langle 4,5,6\rangle$}\label{fig:regdiv}
\end{figure}
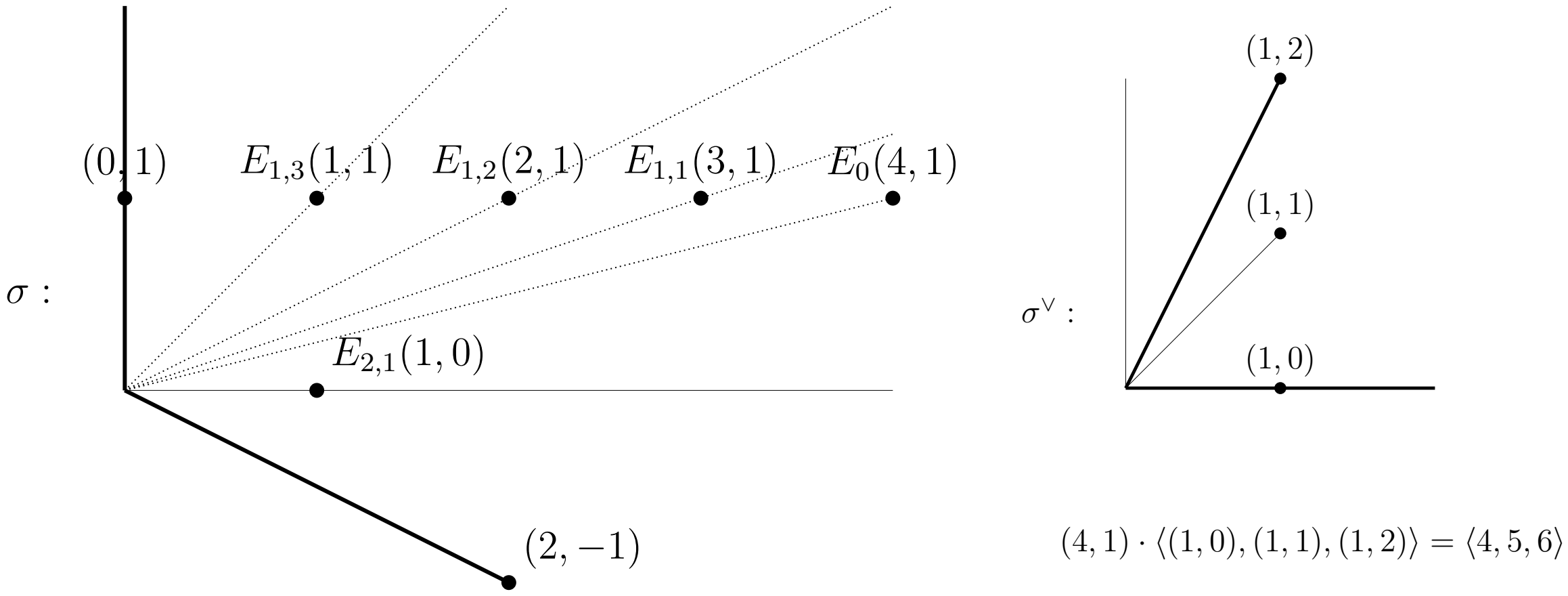

\end{ex}
\subsection{Minimal representations}

\begin{definition}
    We say that an element of the given toric generators is \emph{redundant} if its omission from the generating set does not change the generated semigroup. In particular, we say than an ordered generating set is \emph{minimal} if contains no redundant generators.
\end{definition}

\begin{definition}
    Let $\Se$ be a proportionally modular numerical semigroup. We say that a
    representation $\Gamma$ is 
    a minimal representation of $\Se$ if $\Se=\Se_{\Gamma}$ and $G_{tor}(\Gamma)$ gives the minimal generating set of $\Se$ (in some order).
\end{definition}

\begin{remark}
    Note that if the minimal generators can be organized in different bamboo sequences, then the corresponding toric representations are different, but all of them are minimal. Eg., consider the bamboo sequences $\{3,4,5\}$ and $\{4,3,5\}$. The corresponding toric  representations are generated by the Seifert invariants $(-1;(3,2),(5,1))$ with $(n,q)=(2,1)$, and respectively $(-1;(4,1),(5,3))$ with $(n,q)=(3,2)$.  
\end{remark}
In this subsection, we will characterize the minimal representations of proportionally modular numerical semigroups.
\vspace{0.3cm}

Let us fix  $\Gamma$ determined by $(-1,(\al_1,\w_1),(\al_2,\w_2))$, and for ease of presentation, we introduce the following notation:
\begin{itemize}
    \item $G_{tor}(\Gamma)=:(g_{-l},g_{-(l-1)},\dots,g_0,\dots,g_{r-1}, g_{r})$, where the generators are indexed in such a way that $g_0=\min G_{tor}(\Gamma)$ (cf. Proposition \ref{prop:BS}(5)). Similarly, let $\mathcal{Q}:=\{(Q_{-l},\dots, Q_{r})\}$ be the minimal generating set of $\sigdu\cap \Z^2$, ordered in such a way that $g_i=(u,v)\cdot Q_i$ for all $-l\leq i\leq r$.
    \item $G_{i_1:i_2}:=\{g_j:i_1\leq j \leq i_2\}$  and 
    similarly  $\mathcal{Q}_{i_1:i_2}:=\{Q_j:i_1\leq j \leq i_2\}$ for all $-l\leq i_1\leq i_2\leq r$. Furthermore, let $\langle G_{i_1:i_2}\rangle$ be the numerical semigroup generated by the set $G_{i_1:i_2}$, while $\langle \mathcal{Q}_{i_1:i_2}\rangle$ the monoid consisting of the lattice points of the cone generated by $Q_{i_1}$ and $Q_{i_2}$.

    \item Above we use the ordering determined by the choice of the first element 
    $Q_{-l}=(1,0)$, hence $g_{-l}=u$ and $g_{-(l-1)}=u+v$.
\end{itemize}
\begin{lemma}
\label{lm:non_generators}
    For any $i\in\Z$ with $-l<i\leq r$ one has
    \[
    Q_i+(v,-u)\geq (0,0)\iff 
    \begin{cases}
        Q_i+(v,-u)\in \langle \cQ_{-l:i-1}\rangle\\
        \langle G_{-l:i-1}\rangle=\langle G_{-l:i}\rangle
    \end{cases}
    \]
\end{lemma}
\begin{proof}
    Assume that $Q:=Q_i+(v,-u)\geq (0,0)$. First, we claim that $Q\in\langle \cQ_{-l:i}\rangle $.
    Indeed, since $Q$ sits in the first quadrant and the cone of 
    $\langle \cQ_{-l:i}\rangle$ is generated by $Q_{-l}=(1,0)$ and $Q_{i}$, 
    it is sufficient to check the following inequality:
    \[
    \frac{y(Q)}{x(Q)}=\frac{y(Q_i)-u}{x(Q_i)+v}\leq \frac{y(Q_i)}{x(Q_i)},
    \]
    where $x(\cdot)$ and $y(\cdot)$ denote the first and second coordinates of a vector, respectively. 
    Then the inequality is equivalent to $0\leq u x(Q_i)+v y(Q_i)=(u,v)\cdot Q_i=g_i$, which proves  the claim.
    
    If $Q\in \langle \cQ_{i-1:i}\rangle$, then from regularity there exist uniquely   $k_1,k_2\in\Z_{\geq 0}$ such that $Q=k_1 Q_{i-1}+k_2Q_i$. Taking the product with $(u,v)$ gives $g_i=k_1 g_{i-1}+k_2 g_i$. 
    Since $k_1g_{i-1}\geq 0$ we obtain that $k_2\not\geq 2$. If $k_2=1$ then $k_1g_{i-1}=0$, hence $k_1=0$. But then $Q=Q_i$ and  $(v,-u)=(0,0)$, a contradiction. 
    On the other hand, if $k_2=0$ then $Q=k_1Q_{i-1}\in \langle \cQ_{-l:i-1}\rangle$.
Finally, 
since the cones of $\langle \cQ_{j:j+1}\rangle, -l\leq j\leq i-2$ provide the regular subdivision of $\langle \cQ_{-l:i-1}\rangle$, in all other cases 
  $Q\in \langle \cQ_{-l:i-1}\rangle$ as well.
  Moreover,  $\langle G_{-l:i-1}\rangle=\langle G_{-l:i}\rangle$ since 
    \[
    g_i=(u,v)\cdot Q_i=(u,v)\cdot Q\in(u,v)\cdot\langle \cQ_{-l:i-1}\rangle=\langle G_{-l:i-1}\rangle.
    \]

    The other direction immediately follows from the fact that $\langle \cQ_{-l:i-1}\rangle$ sits in the first quadrant.
\end{proof}
\begin{lemma}
\label{lm:min_end}
        The bamboo sequence $G_{-l:r}$ is a non-minimal generating set of $\langle G_{-l:r}\rangle$ if and only if
         either $g_{-l}$ or $g_{r}$ is a redundant generator. 
\end{lemma}
\begin{proof}
    Suppose there exists $i\in\Z$ ($-l\leq i\leq r$) such that
    $\langle G_{-l:r}\rangle=\langle G_{-l:r}\setminus\{g_i\}\rangle.$
    Then $i\neq 0$ by the minimality of $g_0$. 
    We assume first that $i>0$. 
    From the ordering we have $g_i<g_{j}$ for all $i<j$, which 
    implies that $g_i\in\langle G_{-l:i-1}\rangle$. By the toric construction  
    this means that there exists $Q\in\langle \cQ_{-l:i-1}\rangle$ such that $(u,v)\cdot Q=g_i=(u,v)\cdot Q_i$, or, 
    equivalently, $Q=Q_i+k\cdot (v,-u)$ for some $k\in\Z$. Next we prove  that $k>0$.
    
     If $Q_i=(a,b)$ then write $Q_i^\perp:=(b,-a)$ for its orthogonal.
    Then $(v, -u)\cdot Q_i^\perp= (u,v)\cdot Q_i=g_i>0$. On the other hand, $k(v,-u)\cdot Q_i^\perp= Q\cdot Q_i^\perp>0$, hence $k>0$.

    Since  $\langle \cQ_{-l:i}\rangle$ is convex, 
    it must contain $Q':=\frac{1}{k}Q+\frac{k-1}{k}Q_i=Q_i+(v,-u)$,
    hence $Q_i+(v,-u)\geq (0,0)$. Since $Q_{-l},\dots,Q_{r}$ are the lattice points on the convex hull of $\sigdu\cap\Z^2$, one obtaines  that $(1,0)=Q_{-l}\leq Q_{-(l-1)}\leq\dots \leq Q_{r-1}\leq Q_r$. This implies  
    $Q_j+(v,-u)\geq (0,0)$ for all $j\geq i$.
    Iteratively, applying Lemma \ref{lm:non_generators},  we deduce that
    \[
    \langle G_{-l,i-1}\rangle=\langle G_{-l,i}\rangle=\dots=\langle G_{-l,r-1}\rangle=\langle G_{-l,r}\rangle,
    \]
    which means  $g_{r}$ is a redundant generator. 
    
    Similarly, in the case $i<0$ we get that $g_{-l}$ is a redundant  generator.
\end{proof}
Note that, since  $Q_r=(q,n)$ is the last generator of $\sigdu\cap\Z^2$, and by  Corollary \ref{cor:uv_from_sf} $(u,v)=(\al_1,\frac{\al_2-q\al_1}{n})$.
Therefore, using Lemma \ref{lm:non_generators}, we can reformulate the fact that 
 $g_{r}$ is a redundant  generator into the 
 following equivalent statements:
\[
(q,n)+(v,-u)\geq 0 \iff
\begin{cases}
    nq\geq q\al_1-\al_2\\
    n\geq \al_1
\end{cases}
\iff n\geq \al_1.
\]
Similarly, $g_{-l}$ is a redundant generator if and only if  $n\geq \al_2$. Therefore, as a summary of the above discussions, we get the following result. 

\begin{thm}
    \label{thm:min_repr}
    Let $\Gamma$ be a canonical equivariant resolution graph of $X_{n,q}$ with  Seifert invariants $(-1,(\al_1,\w_1),(\al_2,\w_2))$. 
    Then 
        $\Gamma$ is a minimal representation if and only if $\al_1,\al_2>n$.
\end{thm}
\bekezdes  Now, we can ask the following natural question: 
\begin{center}
{\it Is it possible to obtain a minimal representation from an arbitrary one? }
\end{center}
The answer is affirmative, as will be explained in the next paragraphs.
\vspace{0.3cm}

    Assume $\Gamma$ is a non-minimal representation of $S_{\Gamma}$. Because of the symmetry of  reversing the ordering of the bamboo sequence, we can assume that $n\geq\al_1$.  We can  construct another canonical equivariant resolution graph $\Gamma^-$
    such that  $S_{\Gamma}=S_{\Gamma^-}$, but  $G_{tor}(\Gamma^-)$ is strictly contained in $G_{tor}(\Gamma)$. We will also use the $^-$ notation for various invariants such as $n^-,q^-$, etc.
    
    Indeed, using Lemma \ref{lm:min_end}, we know that $g_r$ is a redundant generator, so it suffices to set $\Gamma^-=\Gamma_{tor}(g_{-l},\dots,g_{r-1})$.  However, later we will need  the invariants of $\Gamma^-$ explicitly, so it is worth discussing the explicit construction of $\Gamma^-$.
    
    The omission of $g_r$ from $G_{-l:r}$ is equivalent, on the level of toric geometry, with the omission of $Q_{r}$ from the set of generators $\cQ_{-l:r}$. This way
     we  define a new dual cone $(\sig^-)^{\vee}$ such that $(\sig^-)^\vee\cap\Z^2=\langle \cQ_{-l:r-1}\rangle$, or, 
    equivalently, $(\sig^-)^\vee=\langle(1,0), Q_{r-1}\rangle$.  
    Notice that the rays going trough the origin and the lattice points in $\cQ_{-l,r}$ provide the regular decomposition of $\sigdu$.
 By omitting $Q_{r}$ from this set, we omit the last regular cone from this decomposition, but the rest remain regular, so $\cQ_{-l,r-1}$ is the minimal generating set of $(\sigdu)^-\cap\Z^2$.
    
    We know that $Q_r=(q,n)$ and we would like to determine $Q_{r-1}=(q^-,n^-)$. The lattice points in  $\cQ_{-l:r}$ are provided by the continued fraction connecting $Q_0=(1,0)$ and $Q_r=(q,n)$.
    That continued fraction is exactly $n/(n-q)$. Furthermore, if we reverse the order of the lattice points, we would get 
    the continued fraction $\frac{n}{(n-q)^{-1}\mod{n}}=\frac{n}{n-q'}$.  Therefore $Q_0+(n-q')Q_r=n Q_{r-1}$, which implies
    \begin{equation}\label{eq:nq-}
    (q^-,n^-)=\frac{1}{n}(Q_0+(n-q')Q_r)=\Big(q-\frac{qq'-1}{n},n-q'\Big).
    \end{equation}
     Using Lemma \ref{lm:prop_trep}, we can determine $(\al_1,\w_1)^-$ and $(u,v)^-$ 
     from the first two elements of $G_{-l:r-1}$. But these are  
     the first two elemenst of $G_{-l:r}$ too, hence $(\al_1,\w_1)^-=(\al_1,\w_1)$
     and $(u,v)^-=(u,v)$. 
     $\al_2^-$ is calculated from the determinant 
     \[ 
        \al_2^-=\Big\vert\det\left(\begin{array}{cc}
             u&v  \\
             n^-&-q^- 
        \end{array}\right)\Big\vert
        =\al_1\Big(q-\frac{qq'-1}{n}\Big)+\frac{\al_2-q\al_1}{n}(n-q')=\frac{\al_1+(n-q')\al_2}{n},
    \] 
    while $w_2^-$ from the identity $n^-=\al_1\al_2^--\al_2^-\w_1-\al_1\w_2^-$. That is, 
    \[
    w^-_2=\frac{\al_1-\w_1+(n-q')w_2}{n}.
    \]
    In conclusion, we have proved the following. 
    \begin{lemma}
    \label{lm:repr_reduction}\
    Let $\Gamma$ be defined by the Seifert invariants $(-1,(\al_1,\w_1),(\al_2,\w_2))$
    such that $n\geq \al_1$. If $\Gamma^{-}$ is defined by the Seifert invariants
    \[
    \Big(-1,(\al_1,\w_1),\Big(\frac{\al_1+(n-q')\al_2}{n},\frac{\al_1-\w_1+(n-q')w_2}{n}\Big)\Big)
    \]
    then
    \[
    S_{\Gamma^-}=S_{\Gamma}\quad\text{and}\quad G_{tor}(\Gamma^-)\subsetneq G_{tor}(\Gamma).
    \]
\end{lemma}
Since $G_{tor}(\Gamma)$ contains finitely many redundant generators, after finitely many applications of Lemma \ref{lm:repr_reduction} we will obtain a minimal representation.

\section{Some invariants of proportionally modular
numerical semigroups}\label{s:Formulas}

\subsection{The genus}\label{ss:genus}\

\vspace{2mm}

Let $\mathcal{S}$ be a non-trivial 
proportionally modular numerical semigroup and we consider  its toric representation $\Gamma$ associated with a fixed system of generators. Then, $\Gamma$ is the  canonical equivariant resolution graph of the cyclic quotient singularity $X_{n,q}$ with Seifert invariants $(-1;(\alpha_1,\omega_1),(\alpha_2,\omega_2))$. 

Since $X_{n,q}$ is a rational singularity, by \cite[see (30) and (34)]{art_lbn} the genus of $\mathcal{S}$, denoted by $g(\Se)$, equals 
\begin{equation}\label{eq:genusrat}
g(\mathcal{S})=\chi(Z_K+E_0^*)-\chi(s_{[Z_K+E_0^*]}),
\end{equation}
where $\chi$ is the Riemann-Roch function defined in subsection \ref{ss:speccycles}.
The first term equals $\chi(Z_K+E_0^*)=\chi(-E_0^*)=(Z_K+E_0^*,-E_0^*)/2$, which is half the $E_0$-coefficient of the cycle $Z_K+E_0^*$. Hence,  by a calculation (see eg. \cite[2.2.3]{art_lb}) we obtain 
\begin{equation}\label{eq:chicalc}
\chi(Z_K+E_0^*)=\frac{1}{2}+\frac{1}{2n}(\alpha_1\alpha_2-\alpha_1-\alpha_2),
\end{equation}
where  the last equality follows by (\ref{eq:nGamma}).

Regarding  the second term, we recall that 
$\chi(s_h)$  is independent of the choice of the resolution. Here $h\in H$ is  identified in the two resolutions via  $\bar{\psi^*}$,
where $\psi$ denotes the modification $\tilde{X}\to\tilde{X}_{min}$, cf.
 Lemma \ref{lm:invchi}. In particular, we can reduce the computation of  
$\chi(s_{[Z_K+E_0^*]})$ (an object of $\Gamma$) to  the level of the minimal resolution graph 
$\Gamma_{min}$.

Since both graphs $\Gamma$ and $\Gamma_{min}$ are bamboos, in both cases any element of $H$ can be generated by the
dual vector of one of  end vertices.
Consider the notations from section \ref{ss:SeifertCQS} and we choose the ordering of the Seifert invariants $(\alpha_i,\omega_i)$ of $\Gamma$ and the vertices of $\Gamma_{min}$ in such a way that the end-vertex $v_{2s_2}$ of $\Gamma$ corresponds to the end-vertex $v_s$ of $\Gamma_{min}$.
This means that $\psi(E_{2s_2}(\Gamma))\subset E_s(\Gamma_{min})$.

We claim  that in $H$ we have the identification $\bar{\psi^*}([E^*_s(\Gamma_{min})])=
[E^*_{2s_2}(\Gamma)]$. This can be proved in two ways. Either, by induction, by proving for each elementary blow step an identity of type $\psi^*(E^*_s(\Gamma_{min}))+F=E^*_{2s_2}(\Gamma)$ for some integral cycle $F$.
Or, by observing that in the plumbing constructions of $\tilde{X}$ respectively $\tilde{X}_{min}$, the
homological class of the 
generic $S^1$ fiber in $\tilde{X}$ around $E^*_{2s_2}(\Gamma)$ is mapped by $\psi$
in the homological class of the 
generic $S^1$ fiber in $\tilde{X}_{min}$ around $E^*_s(\Gamma_{min})$. 
Now, $\bar{\psi^*}([E^*_s(\Gamma)])=
[E^*_{2s_2}(\Gamma)]$ is the cohomological dual statement of this fact.

Next we focus first on the graph $\Gamma$. Here we know that 
$[E^*_{2s_2}]$ generate $H$, hence we can find an integer $a$ $(0\leq a<n$) such that $[Z_K+E^*_0]=[aE^*_{2s_2}]$ ($a$ will be computed  below.)

 Then $[Z_K+E^*_{0}]=[aE^*_{2s_2}]=\bar{\psi^*}([aE^*_s])$, hence by Lemma \ref{lem:sinv}
 $s_{[Z_K+E^*_{0}]}=s_{\bar{\psi^*}([aE^*_s])}=\psi^*s_{[aE^*_s]}$. Finally, 
 by Lemma \ref{lm:invchi},  $\chi(s_{[Z_K+E^*_{0}]})=\chi(\psi^*s_{[aE^*_s]})=
 \chi(s_{[aE^*_s]})$.

The point is that, by  \cite[(6.6.11)]{book_nemethi},  $\chi(s_{[aE^*_s]})$ can be expressed in terms of the combinatorial data of
$\Gamma_{min}$. Using that formula  we have 
\begin{equation}\label{eq:chimin}
\chi(s_{[Z_K+E^*_0]})=\frac{a(1-n)}{2n}+\sum_{i=1}^a\Big\{\frac{iq'}{n}\Big\},
\end{equation}
where $0\leq a<n$ is determined by  $[Z_K+E^*_0]=[aE^*_{2s_2}]$ (cycles considered  in $\Gamma$).

Next, we determine $a$. By (\ref{ZK-E}) and (\ref{Gamma}) we deduce that $[Z_K+E^*_0]=(\alpha_2-q_{\Gamma}-1)\cdot [E^*_{2s_2}]$, or, using Lemma \ref{qGamma}, this can be written as $a\cdot [E^*_{2s_2}]$, where $a=(\alpha_2-q-1)\ \textrm{mod} \ n $. 

Finally, summarizing (\ref{eq:genusrat}), (\ref{eq:chicalc}) and (\ref{eq:chimin}) we arrive to the following formula for the genus of the proportionally modular semigroup $\mathcal{S}$.

\begin{thm}\label{thm:genus}
    \begin{equation}\label{eq:genus}
        g(\mathcal{S})=\frac{1}{2}+\frac{1}{2n}(\alpha_1\alpha_2+a(n-1)-\alpha_1-\alpha_2)-\sum_{i=1}^a\Big\{\frac{iq'}{n}\Big\},
    \end{equation}
where $0\leq a<n$ is given by $a=(\alpha_2-q-1)\ \textrm{mod} \ n $.    
\end{thm}

\begin{example} (1) \ Assume that  $(n,q)=(1,0)$, that is,  $X_{n,q}$ is smooth. Then (\ref{eq:genus}) gives the well-known formula 
$g(\Se)=(\al_1\al_2-\al_1-\al_2+1)/2$. 
Indeed, in this case $-1=-\alpha_1\alpha_2+\alpha_2\omega_1+\alpha_1\omega_2$, hence 
${\rm gcd}(\alpha_1,\alpha_2)=1$.  Moreover, 
 $\Gamma$ is the minimal embedded resolution graph of the 
 irreducible plane curve singularity $u^{\alpha_1}+v^{\alpha_2}=0$, and $\Se$ equals  the semigroup of values  $\Se=\langle \al_1,\al_2\rangle$
 associated with this curve singularity.  See also \cite{art_lb,art_lbn}.

  (2) \ Consider the special case when $(\alpha_1,\omega_1)=(1,0)$, that is the first vertex of $\Gamma$ is the central vertex. By definition $q_{\Gamma}=\alpha_2$ which implies immediately that $a=-1 \mod{n}=n-1$. Therefore, (\ref{eq:genus}) reduces to $g(\mathcal{S})=(n-1)/2 \ - \sum_{i=1}^{n-1}\{iq'/n\}$. Since $(n,q')=1$, $q'$ generates $\mathbb{Z}_n$ and one implies that $\sum_{i=1}^{n-1}\{iq'/n\}=\sum_{j=1}^{n-1}j/n=(n-1)/2$. Hence, we get $g(\mathcal{S})=0$. One the other hand, the expression of the quasi-linear function $N(\ell)=\ell-\lceil \omega_2\ell/\alpha_2\rceil$ gives $N(1)=0$, that is $\mathcal{S}=\mathbb{N}$ in this case, which confirms the formula.
\end{example}

\begin{remark}
We note that the formulas used above are also applicable in the case $b_0 > 1$. However, since the numerical semigroup is trivial in this case, for the sake of simplicity, we have excluded it from the discussion of the formulas for both the genus and the Frobenius number.
\end{remark}

\subsection{The Frobenius number}\label{ss:Frob}
Next we determine the Frobenius number of $\mathcal{S}$. 
\begin{thm}\label{thm:Frob}
Let $\mathcal{S}$ be a proportionally modular numerical semigroup represented the canonical equivariant resolution $\Gamma$ of the cyclic quotient singularity $X_{n,q}$ with Seifert invariants $(-1,(\al_1,\w_1),(\al_2,\w_2))$. Then 
\begin{equation}
f_{S}=\frac{1}{n}(\al_1\al_2-(\bar a_1+1)\al_2-(\bar a_2+1)\al_1)
\end{equation}
where $0\leq \bar a_1< \al_1$, $0\leq \bar a_2<\al_2$ are the unique integer solutions of the following system
\begin{equation*}
\begin{cases}
    \bar a_1 q+\bar a_2\equiv a \mod n\\
    1-\ell+\left[\frac{\ell\w_1+\bar a_1}{\al_1}\right]+\left[\frac{\ell\w_2+\bar a_2}{\al_2}\right]\leq 0 \ \ \mbox{ for every} \ \ell>0,
\end{cases}
\end{equation*}
where $a=(\alpha_2-q-1) \mod n$, and $[x]$ is the integer part of $x$.    
\end{thm}

\begin{proof}
 In general, \cite{art_sf}[Theorem 6.2.3]
    gives the following expression for the Frobenius number of a representable semigroup $\Se$: 
    \[
    f_{\Se}=m_0(Z_K-E+E_0^*-s_{[Z_K-E+E^*_0]}),
    \]
    where $m_0(l)$ is the $E_0$-coefficient of the cycle $l\in L_{\Q}$. 

    In our case, by (\ref{ZK-E}) we have $Z_K-E+E_0^*=E_0^*-E^*_{1s_1}-E^*_{2s_2}$. Therefore, the contribution of the first part in the previous formula is  $m_0(Z_K-E+E_0^*)=(\al_1\al_2-\al_1-\al_2)/n$. 
    
    Next, we will calculate $m_0(s_{[Z_K-E+E^*_0]})=m_0(s_{[Z_K+E^*_0]})=
    m_0(s_{[aE^*_{2s_2}]})$, where $a=(\alpha_2-q-1)\mod n$. 
    See the discussion from  subsection \ref{ss:genus} regarding 
$s_{[aE^*_{2s_2}]}$.

We use the notation  $s_a:=s_h$  associated with $h= [aE_{2s_2}^*]$. 
We follow \cite{NemOSZ}.

    Let us write $s_a=a_0E^*_0+\sum_{i=1}^2\sum_{j=1}^{s_i} a_{ij} E^*_{ij}$. The first observation is that, by Lemma \ref{lem:sinv}, 
    the non-zero coefficients in this expression (that is, the arrows of $s_a$ in $\Gamma$) correspond to vertices of $\Gamma$ which are all 
    strict transforms from vertices of $\Gamma_{min}$. 
   Since $E_0$ is a $(-1)$ curve,  $a_0=0$. 
   Then, associated with the multiplicities $\{a_{ij}\}_{i,j}$ we define the  integers 
    $$\bar a_i:=\sum_{t\geq 1}n^{\Gamma,i}_{t+1,s_i}a_{it},$$ 
    where $n^{\Gamma,i}_{t+1,s_i}$ are the determinants defined at the end of section \ref{ss:whss}. These introduce the `reduced' cycle $s_{a,red}:=\bar a_1E^*_{1s_1}+\bar a_2 E^*_{2s_2}$. The point is that, on one hand, $s_{a,red}-s_a\in L$ which implies that $[s_{a,red}]=[s_a]$, and 
    $$m_0(s_a)=m_0(s_{a,red})=\bar a_1\frac{\al_2}{n}+\bar a_2 \frac{\al_1}{n}.$$ 
    On the other hand, there is a one-to-one correspondence between the set of integers $(a_{ij})_{i,j}$ which are multiplicities of the arrows of an $s_h$ and the pairs of integers $(\bar a_1,\bar a_2)$ which are solutions of the system of inequalities
    $$1-\ell+\left[\frac{\ell\w_1+\bar a_1}{\al_1}\right]+\left[\frac{\ell\w_2+\bar a_2}{\al_2}\right]\leq 0 \ \ \mbox{ for every} \ \ell>0,$$
    with the conditions $0\leq \bar a_i< \al_i$ (see \cite{NemOSZ} or \cite[Example 6.6.20]{book_nemethi}). 
    
    In particular, by specifying $[s_{a,red}]=a\cdot [E_{2s_2}^*]$ we get the modular identity $\bar a_1 q+\bar a_2\equiv a \mod n$, which together with the previous system of inequalities uniquely determines $(\bar a_1,\bar a_2)$. 
    
    Furthermore, we conclude that the Frobenius number can be expressed as $f_{S}=(\al_1\al_2-(\bar a_1+1)\al_2-(\bar a_2+1)\al_1)/n$.

\end{proof}

\bekezdes {\bf Calculation of $\bar a_i$ in terms of the minimal resolution $\Gamma_{min}$.} 

The fact that the support set and the multiplicities $a_i$ of the arrows of $s_a$ are the same on both resolutions $\Gamma_{min}$ and $\Gamma$, allows us the inductive calculation of $\bar a_i$ ($i=1,2$) on $\Gamma_{min}$ as follows. 

First, recall from \cite[Example 6.6.18]{book_nemethi} that in $\Gamma_{min}$ the set of multiplicities $(a_1,\dots,a_s)$ of $s_a$ satisfies the inequalities of the following system:
\begin{equation*}
\begin{cases}
 a_1\geq 0, \dots, a_s\geq 0 \\
 n_{t+1,s}a_t+n_{t+2,s}a_{t+1}+\dots+n_{ss}a_{s-1}+a_s< n_{ts} \ \ \mbox{for any} \ 1\leq t\leq s,
\end{cases}
\end{equation*}
where now $n_{ij}$ are the sub-determinants in $\Gamma_{min}$ as in section \ref{ss:gammamin}. 
Furthermore, the integer $a$ can be recovered from this set by $a=n_{2s}a_1+n_{3s}a_2+\dots+n_{ss}a_{s-1}+a_s$. Conversely, any $0\leq a<n$ determines inductively the entries $a_1,\dots,a_s$ by
\begin{equation}\label{eq:recai}
a_t=\Big[\frac{a-\sum_{i=1}^{t-1} n_{i+1,s}a_i}{n_{t+1,s}}\Big].
\end{equation}

Now, in particular, we are interested in the calculation of the integers $\{\bar a_i\}$ associated with $a=(\al_2-q-1)\mod n$. Let us assume that, in the construction of $\Gamma$ from $\Gamma_{min}$, we start with blowing-up the edge between $v_k$ and $v_{k+1}$ for some $k\in \{0,\dots,s\}$.
Then  the generated subgraphs in $\Gamma_{min}$ of the vertices $v_1,\dots,v_{k-1}$ and $v_{k+2},\dots,v_s$, respectively, correspond to the same subgraphs in $\Gamma$. This, together with the invariance of the arrows of $s_a$, implies that $\bar a_1=\sum_{t=1}^k n_{1,t-1}a_t$  and $\bar a_2=\sum_{t=k+1}^s n_{t+1,s} a_t$, where the determinants $n_{i,j}$ are considered in $\Gamma_{min}$. 
Therefore, first we can calculate the integers $a_1,\dots, a_k$ inductively using (\ref{eq:recai}), then we get the integers $\bar a_i$ using the formulae:
\begin{equation}
\bar a_1=\sum_{t=1}^k n_{1,t-1}a_t \ \ \mbox{and} \ \ \bar a_2=a-\sum_{t=1}^k n_{t+1,s}a_t.
\end{equation}

\begin{remark}
Consider the special case when \emph{the arrows of $s_a$ are supported only on the end-vertices of $\Gamma_{min}$} for $a=\al_2-q-1 \mod n$. That is, expressed on the minimal resolution we have $s_a=s_{a,red}=a_1E^*_1+a_sE^*_s$. Then, by (\ref{eq:recai}) we get $a_1=[a/q]$ and $a_s=a-q\cdot[a/q]$. Therefore, in this case the Frobenius number is expressed by the following simple formula:
\begin{equation*}
    f_{S}=\frac{1}{n}\Big(\al_1\al_2-\big(\Big[\frac{a}{q}\Big]+1\big)\al_2-\big(a-q\Big[\frac{a}{q}\Big]+1\big)\al_1\Big).
\end{equation*}

Though this special situation covers many interesting examples and cases, in general the above assumption regarding  $s_a$ does not hold, as will be shown by the next example. 
\end{remark}

\begin{example}
We consider the graph 
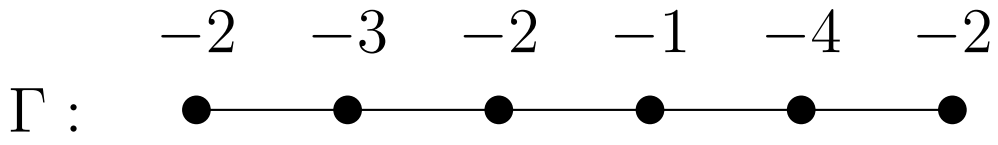
\begin{center}
\begin{tikzpicture}
    \draw (-4,0) node {$\Gamma:$};
    \draw (-3,0.5) node {$-2$};
    \draw (-2,0.5) node {$-3$};
    \draw  (-1,0.5) node {$-2$};
    \draw  (0,0.5) node {$-1$};
    \draw  (1,0.5) node {$-4$};
    \draw  (2,0.5) node {$-2$};
    \foreach \i in {-3,...,2}
    {\draw[fill=black] (\i,0) circle(2.5pt); }
    \foreach \i in {-3,...,1}
    {\draw (\i,0)--(\i+1,0); },      
\end{tikzpicture}
\end{center}
associated with Seifert invariants $(\al_1,\w_1)=(8,5);(\al_2,\w_2)=(7,2)$. If we blow down $\Gamma$, one can see that $\Gamma_{min}$ consists of four $(-2)$-vertices (denoted by $\{v_i\}_{i=1}^4$) such that $v_4$ corresponds to the vertex $v_{2,2}$ of $\Gamma$, hence $(n,q)=(5,4)$ and $q'=4$.

First, we calculate the genus of $\mathcal{S}_{\Gamma}$ based on the formula in (\ref{eq:genus}). Thus, we have  $a=(\al_2-q-1)\mod n=2$ and the genus is equal to
$$g(\mathcal{S}_{\Gamma})=\frac{1}{2}+\frac{1}{10}(8\cdot7-2\cdot4-8-7) - \sum_{i=1}^2\Big\{ \frac{4i}{5} \Big\}=4.$$

Next, we calculate the Frobenius number. In order to proceed, first we look for the arrows of $s_2$ associated with the class $2\cdot[E^*_4]$ and calculate the integers $\bar a_1,\bar a_2$. Note that in $\Gamma_{min}$ the blow up takes place between the vertices $v_2$ and $v_3$, hence we get $a_1=[a/q]=0$, $a_2=[(a-n_{2,4}a_1)/n_{3,4}]=0$, so there are no arrows on the left hand side of $\Gamma$ and $\bar a_1=0$. From this we get $\bar a_2=a=2$. In fact, the only arrow of $s_2$ is realized on $v_3$ (which corresponds to $v_{2,1}$ on $\Gamma$) with multiplicity $a_3=1$.  Therefore, we get
\[
f_{\Se_\Gamma}=\frac{1}{5}(8\cdot7-(0+1)\cdot 7-(2+1)\cdot 8)=5.
\]
(Of course, one can compute directly $m_0(s_2)$ on the graphs $\Gamma$ as well.)

On the other hand,  the graph $\Gamma$ represents the semigroup associated with the toric generators $\langle 8,3,7\rangle$. Hence, the set of gaps is $\{1,2,4,5\}$, which supports our calculations. 

\end{example}

\section{On modular numerical semigroups}\label{s:modular}

Recall from section \ref{ss:PM} that a numerical semigroup is modular if it has a Diophantine representation of type $S(a,b,1)$. In this way, they form a subclass in the class of proportionally modular numerical semigroups. 

In their monograph \cite{book_nsgp}, Rosales and García-Sánchez formulated  the  problem \cite{book_nsgp} of characterizing modular numerical subgroups,
more specifically,
  what additional characteristic properties must be imposed on the generators.

In this section, using the method developed in the present article, we answer this question  and provide such a characterization.

\subsection{Modular numerical semigroups via toric representations}\label{ss:mnsg}\

\vspace{2mm}

By Proposition \ref{pr:sf_to_dioph} we already know that a proportionally modular numerical semigroup $\mathcal{S}_{\Gamma}$ associated with $\Gamma$, with Seifert invariants $(-1,(\al_1,\w_1),(\al_2,\w_2))$, has an associated Diophantine representation $S(\al(1-\frac{w_1}{\al_1}),\al,\oo)$, where $\alpha:={\rm lcm} (\al_1,\al_2)$, and  $\oo$ is the order of the element $[E^*_0]\in H$. This immediately implies that a proportionally modular semigroup $\Se$ is modular if it admits a representation $\Gamma$ with $\oo=1$. (This does not imply that any representation $\Gamma$ must have $\oo=1$.)

Next, we  discuss this property in terms of the Seifert invariants.   
\begin{lemma}
\label{lm:gcd=n}
Fix a  canonical equivariant resolution graph $\Gamma$ of  $X_{n,q}$
with Seifert invariants 
    $(-1,(\al_1,\w_1),(\al_2,\w_2))$.   Then 
\begin{center}
    $\oo=1$ \ \ if and only if \ \ $\gcd(\al_1,\al_2)=n$.
\end{center}
\end{lemma}
\begin{proof}
Indeed, by (\ref{eq:sei2}) one knows that $\oo=\al|e|$ and $n=\al_1\al_2|e|$. Hence $n=\al_1\al_2\oo/\al$, which implies the statement. 
\end{proof}

\begin{lemma}\label{lem:modgen}
    Assume that $\gcd(\al_1,\al_2)=n$  and   
    choose $\al_1:=M_1n$, $\al_2:=M_2n$. 
    Then the  integers $0\leq\w_1<\al_1$ and $0\leq\w_2<\al_2$ are uniquely determined  by the following equations:
    \begin{align*}
    (1)& \quad M_1M_2n-w_1M_2-\w_2M_1=1 \ \ \text{and}\\
    (2)& \quad \w_1'=M_1q-M_2 \mod \al_1.
    \end{align*}

\end{lemma}
\begin{proof}
     Identity (1) follows from  (\ref{eq:nGamma}). Indeed, 
      \[
    n=M_1n\cdot M_2n\cdot \Big(1-\frac{\w_1}{M_1 n}-\frac{\w_2}{M_2n}\Big)=M_1M_2n^2-M_2n\w_1-M_1n\w_2.
     \]
    
     For (2) we consider $q_{\Gamma}$ viewed as the determinant of the sub-bamboo $\Gamma\setminus \{v_{1,s_1}\}$ with Seifert invariants $(-1,(\omega_1',\tau_1),(\al_2,\omega_2))$. (Recall that $\omega_1'$ and $\tau_1$ is uniquely determined by the equation $\omega_1'\omega_1=\al_1\tau_1+1$ with $\tau_1<\omega_1'<\alpha_1$, see (\ref{eq:w'}).) Thus, again by (\ref{eq:nGamma}) we get 
    \[
    q_{\Gamma}=\w'_1\al_2\Big(1-\frac{\tau_1}{\w'_1}-\frac{\w_2}{\al_2}\Big), 
    \]
    which can be simplified by using $\tau_1=(\omega_1\cdot \omega_1'-1)/\al_1$ to
    $$q_{\Gamma}=\frac{\w_1'}{\al_1}n+\frac{\al_2}{\al_1}.$$
    Thus, by setting $\al_1=M_1n$ and $\al_2=M_2n$ we get $\w_1'=M_1q_{\Gamma}-M_2$. Now, (the proof of) Lemma \ref{qGamma} deduces that $q_{\Gamma}=q+kn$, for some $k\geq 0$, and since $\omega_1'<\al_1=M_1n$ we must have $\omega_1'\equiv M_1 q-M_2 \mod M_1n$.

\end{proof}

\begin{remark}
    Note that in Lemma \ref{lem:modgen}, for fixed $n,M_1,M_2$ the equation (1) gives all the solutions $(\w_1,\w_2)$ for which the associated $\Gamma$ satisfies $\oo=1$, ie. it is a toric representation of a modular numerical semigroup. If we fix $q$ as well, then (2) specifies the unique solution corresponding to the fixed $n,q,M_1,M_2$. 

    In this way we can generate all  toric representations of modular semigroups, which correspond to modular Diophantine representations. 
\end{remark}

\subsection{Minimal representations of modular numerical semigroups and the characterization}\

\vspace{2mm}

As a consequence of Theorem \ref{thm:min_repr} and section \ref{ss:mnsg} the toric representation $\Gamma$ with $\oo=1$ of a modular numerical semigroup is non-minimal if and only if $M_1=1$ or $M_2=1$. In particular, the Seifert invariants of $\Gamma$ have the form of  $(-1,(n,k),(Mn,M(n-k)-1))$ for some $M,k\in\Z_{>0}$.  
In order to find a minimal representation from such $\Gamma$, we apply Lemma \ref{lm:repr_reduction} and we get a new $\Gamma^{-}$ with $\al_1^-=\al_1=n>n-q'=n^-$ and 
\begin{equation}\label{eq:minus}
\al_2^{-}=\frac{\al_1+(n-q')\al_2}{n}=1+Mn^->n^-.
\end{equation}
Though in general (for a  not necessarily modular case)
one has to apply Lemma \ref{lm:repr_reduction} iteratively several times to obtain the minimal representation, 
in the present modular case, if $\Gamma$ is not minimal then once we apply Lemma \ref{lm:repr_reduction}
we obtain $\alpha_1^->n^-$ and $\alpha_2^->n^-$, hence $\Gamma^-$ is already a minimal representation (cf. Theorem \ref{thm:min_repr}). 

This shows us, on one hand, that the set of toric generators $G_{tor}(\Gamma)$ of $\Gamma$ with $\oo=1$ might contain at most one  redundant generator.

On the other hand, notice that the minimal representation $\Gamma^-$ does not necessarily satisfy $\oo=1$, hence from the minimal set of generators $G_{tor}(\Gamma^-)$ we might not 
be able to decide the 
modularity of the corresponding semigroup via the criterion  $\oo=1$. 

In order to  find the recognition criterion, let us summarize some steps what we already proved, and formulate the recognition strategy.

If the semigroup is modular then it must have a representation $\Gamma$ with $\oo=1$.
Then $\Gamma$ is either minimal or not. 
If it is minimal then this minimal representation must also satisfy $\oo=1$, or ${\rm gcd}(\alpha_1,\alpha_2)={\rm gcd}(g_1, g_e)=n$ (cf. Lemma \ref{lm:prop_tgen}).
If it is not minimal, then by single used Lemma \ref{lm:repr_reduction}, 
$\Gamma^-$ is minimal. This $\Gamma^-$ satisfies additionally the congruence 
$\alpha_2^-\equiv 1 \mod n^-$, cf. (\ref{eq:minus}). The point is that though this minimal 
$\Gamma^-$ might
not satisfies $\oo=1$, from this
$\Gamma^-$ (having the property $\alpha_2^-\equiv 1 \mod n^-$)
one can recover $\Gamma$ (by extending back the generating system and the dual cone), and this extended 
representation satisfies $\oo=1$. 
The property $\alpha_2^-\equiv 1 \mod n^-$ can be reinterpreted also as 
 the last generator of $G_{tor}(\Gamma^-)$ minus $1$ is divisible by the determinant of $\Gamma^-$. 
 
 This observation leads to the following  characterization. 
\begin{thm}
\label{thm_minimality}
    Let $\Se$ be a proportional modular numerical semigroup minimally generated by the bamboo sequence $g_1,\dots,g_e$.
    Then $\Se$ is  modular if and only if it satisfies one of the following conditions:
    \begin{itemize}
        \item[(1)] \ $\gcd(g_1,g_e)=n$,
        \item[(2)] \ $g_1\equiv 1 \mod n$ or $g_e\equiv 1\mod n$,
    \end{itemize}
    where $n$ is determined by the bud fraction $bf(g_1,\dots,g_e)$ as before.

    This is a complete characterization of the modularity in terms of 
any minimal generating set. 
\end{thm}
\begin{proof}
    The necessity of these conditions follows from  our previous discussion, hence  
     it remains to be proven that they are sufficient. 
    
    Assume condition (1) and consider the toric representation $\Gamma$ associated with  $g_1,\dots,g_e$. Then $n=\gcd(g_1,g_e)=\gcd(\al_1,\al_2)$, and the application of Lemma  \ref{lm:gcd=n} implies that $\oo=1$, hence $\Se=\Se_{\Gamma}$ is modular.
    
    If we have the second condition, we may assume that $g_e\equiv1 \mod n$. The other case can be treated the same way by reversing the order of the generators. In this case,
    we will prove that $g_1,\dots,g_e,g_{e+1}=M\cdot g_1$ is a bamboo sequence, where $M:=(g_e-1)/n$, and its associated representation $\Gamma^+$ satisfies $\oo^+=1$, so $\Se$ is modular. 
    
    Indeed, the continued fraction connecting $g_e$ to $g_1$ is $n/(n-q')$, hence one writes $(n-q')g_e+g_1=n g_{e-1}$. This, together with the assumption on $g_e$, implies 
    $g_1\equiv q' \mod{n}$ and $g_1>q'$. Furthermore, 
    \[
    \frac{g_{e-1}+g_{e+1}}{g_e}=\frac{(n-q')g_e+(Mn+1)g_1}{n g_e}=1+\frac{g_1-q'}{n}\in\Z_{>1},
    \]
    where we have used $g_e=Mn+1$. Since $g_1,\dots, g_e$ was originally a bamboo sequence, one sees that $g_1,\dots,g_{e+1}$ also becomes a bamboo sequence too. 
    
    Let  $n^+,q^+$ be associated with the new representation $\Gamma^+$. Again using the continued fraction we get
    \begin{equation}\label{eq:cf+}
    (n^+-(q^+)')g_{e+1}+g_1=n^+g_e.
    \end{equation}
    On the other hand, $\Gamma=(\Gamma^+)^-$, hence $n^+-(q^+)'=n$ by (\ref{eq:nq-}). This transforms (\ref{eq:cf+}) into $(Mn+1)g_1=n^+ g_e$, which implies that $n^+=g_1$. We also know that $\al_1^+=g_1$ and $\al_2^+=Mg_1$, hence  $\gcd(\al_1^+,\al_2^+)=n^+$. 
    Then, by Lemma \ref{lm:gcd=n}, we conclude that $\oo^+=1$ and therefore $\Se_{\Gamma^+}=\Se$ is modular. 
\end{proof}
\begin{ex}
In \cite{PMdef03} it is proved that eg. the semigroup $\Se=G(8,3,10)$ is a proportionally modular numerical semigroup, but not modular. However, the proof is based on listing every 
modular Diophantine inequality providing $\Se$, which can be a tedious task (see \cite[Example 26]{PMdef03}). 

By Theorem \ref{thm_minimality} one can see easily that 
$n/(n-q)=bf(8,3,10)=6/1$, hence $n=6$. Moreover, $8\equiv 2 \mod 6$ and $ 10\equiv 4\mod 6$ 
imply that $\Se=G(8,3,10)$ is indeed not modular.
\end{ex}
\begin{ex}
 In the case of the proportionally modular semigroup $\Se=G(3,4,5)$, one can see that  $bf(3,4,5)=2$ implies $n=2$, $3\equiv 1 \mod 2$ and $5\equiv 1\mod 2$, so $\Se$ is modular. In order to see the modularity at the level of toric representations, by (the proof of) Theorem \ref{thm_minimality} we can construct two representation  with $\oo=1$:  $\Gamma_1:=\Gamma_{tor}(3,4,5,6)$ which is defined by  the Seifert invariants $(-1,(3,2),(6,1))$, hence $\oo_1=6(1-2/3-1/6)=1$. Or, we  we can also consider $\Gamma_2:=\Gamma_{tor}(5,3,4,5)$ with $(-1,(5,3),(5,1))$ and $\oo_2=5(1-3/5-1/5)=1$.
\end{ex}

\begin{ex}
    Assume the proportionally modular semigroup $\Se$ has embedding dimension $3$ and it is generated by the bamboo sequence $g_1,g_2,g_3$. 
    Note that in this case $g_1+g_3=ng_2$ is always true. 
    Moreover, Theorem \ref{thm_minimality} implies that $\Se$ is modular if and only if the generators have the following possible forms:

    (1) \ If $\gcd(g_1,g_3)=n$ then one writes $g_1=M_1n$ and $g_3=M_2n$ with $\gcd(M_1,M_2)=1$, which gives  $g_2=M_1+M_2$. Therefore, in this case $\Se$ is generated by $(M_1n,M_1+M_2,M_2n)$ for some positive integers $M_1,M_2,n$ with $\gcd(M_1,M_2)=\gcd(M_1+M_2,n)=1$.

    (2) \ In the second case assume without loss of generality that $g_1\equiv 1 \mod n$. This implies automatically that $g_3\equiv -1 \mod n$, hence we set $g_1:=M_1n+1$ and $g_3:=M_2n-1$. Then, again $g_2=M_1+M_2$ and the semigroup is minimally generated by $(M_1n+1,M_1+M_2,M_2n-1)$ for some $M_1,M_2,n$. 
This recovers the results of the article \cite{Modularedim3}.
\end{ex}

\subsection{The genus formula revisited}\

\vspace{2mm}

We fix a modular Diophantine representation $S(a,b,1)$ of a modular numerical semigroup $\Se$. By (\ref{eq:dioph_to_sf}) and Lemma \ref{lm:gcd=n} one can associate with it a representation $\Gamma$ for which  
$$n=\gcd(\al_1,\al_2)=\frac{b}{{\rm gcd}(a,b)\cdot {\rm gcd}(a-1,b)}.$$ 

Furthermore, this $\Gamma$ satisfies $\oo=1$, ie. $[E_0^*]=0\in H=\Z_n$, and one can use   \cite{art_CLMN} Theorem 1.3(3b) to get  $\chi(s_{[Z_K+E_0^*]})=\chi(s_{-[E_0^*]})=\chi(s_{0})=0$. Hence, in this case the genus formula (\ref{eq:genusrat}) reads as
\[
g(\Se)=\frac{1}{2}+\frac{1}{2n}\left(\al_1\al_2-\al_1-\al_2\right)\\=\frac{b+1-{\rm gcd}(a,b)-{\rm gcd}(a-1,b)}{2}.
\]
This provides a `geometric' proof  for this well-known formula appearing in \cite[Theorem 5.45]{book_nsgp}.

\bibliographystyle{plain}

\begin{thebibliography}{99}

\bibitem{Artin}
M. Artin.
\newblock On isolated rational singularities of surfaces.
\newblock {\em American Journal of Mathematics}, 88:129--136, 1966.

\bibitem{Assibook}
A. Assi, M. D'Anna and P.A. Garc\'ia-S\'anchez.
\newblock Numerical Semigroups and Applications.
\newblock {\em RSME Springer Series}, Springer Cham, https://doi.org/10.1007/978-3-030-54943-5, 2020.

\bibitem{art_lb}
Zs. Baja and T. L\'aszl\'o.
\newblock Flat semigroups and weighted homogeneous surface singularities.
\newblock {\em Algebraic \& Geometric Topology}, (26):201--226, 2026.


\bibitem{art_lbn}
Zs. Baja, T. L\'aszl\'o and A. N\'emethi.
\newblock Delta invariant of $\mathbb{Q}$-cartier curve germs and the genus of representable numerical semigroups.
\newblock {\em arxiv preprint}, 2026.

\bibitem{Cabanillas}
E. Cabanillas.
\newblock Quotients of numerical semigroups generated by two numbers.
\newblock {\em arXiv:1904.08240v2}, preprint, 2019.

\bibitem{art_CLMN}
J.I. Cogolludo-Agust\'{\i}n, T. L\'{a}szl\'{o}, J. Mart\'{\i}n-Morales and A. N\'{e}methi.
\newblock Delta invariant of curves on rational surfaces 
I. An analytic approach.
\newblock {\em Communications in Contemporary Mathematics}, 24(07):2150052, 2022.

\bibitem{book_fulton}
W. Fulton.
\newblock Introduction to toric varieties.
\newblock {\em Annals of Mathematics Studies}, vol. 131, Princeton Univ. Press, 1993.

\bibitem{Laufer-rational}
H.B. Laufer.
\newblock On rational singularities.
\newblock {\em American Journal of Mathematics}, 94:597--608, 1972.

\bibitem{art_sf}
T. L\'aszl\'o and A. N\'emethi.
\newblock On the geometry of strongly flat semigroups and their generalizations.
\newblock {\em A panorama of singularities: Conference in Celebration of L\^e D\~ung Tr\'ang's 70th birthday}, 742:109--136, 2020.

\bibitem{NemOSZ}
A. N\'emethi.
\newblock On the Ozsv\'ath–Szab\'o invariant of negative definite plumbed 3–manifolds.
\newblock {\em Geometry \& Topology}, 9:991--1042, 2005.

\bibitem{book_nemethi}
A. N\'emethi.
\newblock Normal Surface Singularities. 
\newblock {\em Ergebnisse der Mathematik und ihrer Grenzgebiete. 3. Folge / A Series of Modern Surveys in Mathematics}, vol. 74, Springer Cham, 2022.

\bibitem{NFiltlattice}
A. N\'emethi.
\newblock Filtered lattice homology of surface singularities.
\newblock {\em Journal of the London Mathematical Society}, 2025.

\bibitem{Neumann} W. Neumann.
\newblock Abelian covers of quasihomogeneous surface singularities.
\newblock from: {\em “Singularities Part 2 (Arcata Calif. 1981)”, Proc. Sympos. Pure Math.} 40 
233--244, 1983.

\bibitem{OW} P. Orlik and P. Wagreich.
\newblock Isolated singularities of algebraic surfaces with $\mathbb{C}^*$-action.
\newblock {\em Annals of Math.}, 93:205--228, 1971.

\bibitem{Pinkham} H. Pinkham. Normal surface singularities with
$\mathbb{C}^*$ action, Mth. Ann. 227(2), 183-193 (1977). 

\bibitem{book_riem}
O. Riemenschneider.
\newblock Deformationen von Quotientensingularitäten (nach zyklischen Gruppen).
\newblock {\em Mathematische Annalen}, vol.209, 211--248, 1974.

\bibitem{EquivPMineq}
A.M. Robles-P\'erez and J.C. Rosales.
\newblock Equivalent proportionally modular Diophantine inequalities.
\newblock {\em Arch. Math. (Basel)}, 90,  no.1, 24--30, 2008.

\bibitem{Modularedim3}
A.M. Robles-P\'erez and J.C. Rosales.
\newblock Modular numerical semigroups with embedding dimension equal to three.
\newblock {\em Illinois Journal of Math.}, 55,  no.1, 77--88, 2011.

\bibitem{PMdef03}
J.C. Rosales, P.A. García-Sánchez, J.I. García-García, and J.M. Urbano-Blanco.
\newblock Proportionally modular diophantine inequalities.
\newblock {\em J. Number Theory}, 103:281--294, 2003.

\bibitem{Msgp05}
J.C. Rosales, P.A. García-Sánchez, and J.M. Urbano-Blanco.
\newblock Modular diophantine inequalities and numerical semigroups.
\newblock {\em Pac. J. Math.}, 218:379--398, 2005.

\bibitem{art_pmquotient}
J.~C. Rosales and J.~M. Urbano-Blanco.
\newblock Proportionally modular diophantine inequalities and full semigroups.
\newblock {\em Semigroup Forum}, 72(3):362--374, 2006.

\bibitem{PMgen08}
J.C. Rosales, P.A. García-Sánchez, and J.M. Urbano-Blanco.
\newblock The set of solutions of a proportionally modular diophantine inequality.
\newblock {\em J. Number Theory}, 128:453--467, 2008.

\bibitem{book_nsgp}
J.~C. Rosales and P.~A. García-Sánchez.
\newblock Numerical Semigroups.
\newblock {\em Developments in Mathematics} vol. 20, Springer New York, 1 edition, 2009.

\bibitem{OjedaRos}
I. Ojeda and J.C. Rosales.
\newblock The arithmetic extensions of a numerical semigroup.
\newblock {\em Comm. in Algebra}, 48(9), 3707--3715, 2020.




\end{thebibliography}

\end{document}